\documentclass[11pt,twoside,reqno]{article}
\usepackage[letterpaper,left=1.09in,right=1.09in,top=.98in,bottom=.98in,headheight=14pt,headsep=15pt]{geometry}
\usepackage{newtxtext}
\usepackage{amsmath,amsthm,mathtools}
\usepackage{newtxmath}
\usepackage{microtype,fancyhdr,titlesec}
\usepackage[hidelinks,bookmarksnumbered]{hyperref}
\hypersetup{pdftitle={Entropy and dynamical aspects of subfactors},pdfauthor={Remus Nicoara and Sorin Popa}}
\titleformat{\section}[block]{\centering\bfseries\normalsize}{\thesection.}{.45em}{}
\titlespacing*{\section}{0pt}{15pt plus 3pt minus 2pt}{9pt plus 1pt minus 1pt}
\newtheoremstyle{pp}{7pt plus 2pt minus 1pt}{6pt plus 1pt minus 1pt}{\itshape}{\parindent}{\normalfont}{. ---}{.35em}{\thmnumber{#2. }\thmname{\textsc{#1}}\thmnote{ (#3)}}
\theoremstyle{pp}
\newtheorem{theorem}{Theorem}[section]
\newtheorem{lemma}[theorem]{Lemma}
\newtheorem{proposition}[theorem]{Proposition}
\newtheorem{corollary}[theorem]{Corollary}
\newtheoremstyle{ppr}{7pt}{6pt}{\normalfont}{\parindent}{\normalfont}{. ---}{.35em}{\thmnumber{#2. }\thmname{\textit{#1}}\thmnote{ (#3)}}
\theoremstyle{ppr}
\newtheorem{remark}[theorem]{Remark}

\newtheorem{example}[theorem]{Example}

\renewenvironment{proof}[1][Proof]{\par\pushQED{\qed}\normalfont\smallskip\indent\textit{#1.} ---\enspace\ignorespaces}{\popQED\par\smallskip}

\newcommand{\partproof}[1]{\par\medskip\indent\textit{#1.} ---\enspace\ignorespaces}
\newcommand{\C}{\mathbb C}
\newcommand{\Z}{\mathbb Z}
\newcommand{\F}{\mathbb F}
\newcommand{\T}{\mathbb T}
\newcommand{\Ee}{\mathcal E}
\newcommand{\Ad}{\operatorname{Ad}}
\newcommand{\tr}{\operatorname{tr}}
\newcommand{\End}{\operatorname{End}}
\newcommand{\U}{\mathcal U}
\newcommand{\Ha}{\mathcal H}
\newcommand{\D}{\mathcal D}
\newcommand{\cs}{H}
\newcommand{\cnt}{H_{\rm CNT}}
\newcommand{\K}{\mathcal K}
\newcommand{\I}{\mathcal I}
\newcommand{\spn}{\operatorname{span}}
\newcommand{\one}{\mathbf1}
\newcommand{\Rr}{\mathcal R}
\newcommand{\Tt}{\mathcal T}
\newcommand{\Hom}{\operatorname{Hom}}
\newcommand{\Tr}{\operatorname{Tr}}
\newcommand{\Prob}{\mathbb P}
\newcommand{\E}{\mathbb E}
\newcommand{\Cat}{\mathcal C}
\newcommand{\alg}{\mathcal A}
\newcommand{\st}{\mathsf S}
\newcommand{\ltile}{\mathsf L}
\usepackage{needspace}
\newcommand{\division}[1]{\par\Needspace{9\baselineskip}\bigskip\begin{center}\large\scshape #1\end{center}\nobreak}
\begin{document}
\thispagestyle{plain}
\begin{center}
\vspace*{4pt}
{\Large\bfseries ENTROPY AND DYNAMICAL ASPECTS\\[4pt] OF SUBFACTORS\par}
\vspace{15pt}
{\normalsize By \textsc{Remus Nicoara} and \textsc{Sorin Popa}\par}
\vspace{5pt}
\rule{2.3cm}{.35pt}
\end{center}

\begin{abstract}
The shift on the Jones projections of index $\lambda^{-1}$ defines, in
its bilateral form, an automorphism $\rho_\lambda$ of the hyperfinite
$\mathrm{II}_1$ factor $R$ and, in its unilateral form, an isomorphism
$\sigma_\lambda$ of $R$ onto a subfactor $R_\lambda$ of index
$\lambda^{-1}$. We prove that $\rho_\lambda$ is a Connes--St{\o}rmer
Bernoulli shift at every value of the index. Thus the automorphisms
$\rho_\lambda$ are classified up to conjugacy by their entropy, which is
also the entropy of $\sigma_\lambda$. This leads to the problem of
comparing the entropies of the isomorphisms of a factor onto a given
subfactor of finite index. We prove that for any isomorphism $\rho$ of an
arbitrary separable $\mathrm{II}_1$ factor $M$, not necessarily
hyperfinite, onto a subfactor $N$ of finite index, the least entropy of the
inner perturbations $(\Ad u)\rho$, $u\in\U(N)$, is the entropy of the
restriction of $\rho$ to the algebra generated by the relative commutants
$\rho^j(M)'\cap M$, and that every larger value occurs. When $M$ is the
hyperfinite factor $R$, we deduce that the entropies of all the
isomorphisms of $R$ onto $N$ fill the closed interval
$[H(N'\cap R),+\infty]$. In particular $\sigma_\lambda$ has the least
entropy among the isomorphisms of $R$ onto $R_\lambda$ precisely when
$R_\lambda'\cap R\ne\C$. We also give applications to automorphisms of the
free group factors.
\end{abstract}

\section*{Introduction}

Let $N\subset M$ be a pair of type $\mathrm{II}_1$ factors of finite index $[M:N]=\lambda^{-1}>1$. By iterating Jones' basic construction one obtains a sequence of projections $e_0,e_1,\ldots$ with
\[
        e_i e_{i\pm1}e_i=\lambda e_i,\qquad
        e_i e_j=e_je_i\quad (|i-j|\ge2),\qquad \tau(e_i)=\lambda .
\]
The algebra they generate, with its trace and its distinguished generators, depends only on the index \cite{J,PP}. It is isomorphic to the hyperfinite $\mathrm{II}_1$ factor, which will always be denoted by $R$. The letter $M$ will be used for factors which need not be hyperfinite. Put
\[
 R=\{e_0,e_1,\ldots\}'',\qquad R_\lambda=\{e_1,e_2,\ldots\}'',\qquad
                \sigma_\lambda(e_i)=e_{i+1}\quad(i\ge0).
\]
Then $[R:R_\lambda]=\lambda^{-1}$ and $\sigma_\lambda$ is an isomorphism of $R$ onto $R_\lambda$. By adjoining Jones projections to the left we obtain an automorphism $\rho_\lambda$ of $\widetilde R=\{e_i\mid i\in\Z\}''$, given by the same formula for all $i\in\Z$. We call $\sigma_\lambda$ and $\rho_\lambda$ the unilateral and the bilateral Pimsner--Popa Bernoulli shifts, abbreviated PPB shifts as in \cite{Blog}.

Two problems considered in connection with \cite{PP} and discussed in \cite{Blog}, Q7.1, concern these two ways of looking at the shift.

\smallskip
$1^\circ$ To decide whether $\rho_\lambda$ is a conjugate to a Connes-St{\o}rmer Bernoulli shift, and in 
particular whether it leaves invariant a Cartan subalgebra of $\widetilde R$.

\smallskip
$2^\circ$ To decide whether the entropy of $\sigma_\lambda$ is the least possible among the entropies of all isomorphisms of $R$ onto $R_\lambda$ and, more generally, given a subfactor $N\subset R$ of finite index, to determine the set
\[
                \Ee(N\subset R)=
                \{H(\rho)\mid \rho:R\overset{\sim}{\longrightarrow}N\}.
\]
Here $\rho$ is viewed as an endomorphism of $R$ and $H(\rho)$ denotes its Connes--St{\o}rmer entropy \cite{CS,Ch91}.

For $\lambda<1/4$ it was proved in \cite[Cor.~5.6]{PP} that $\rho_\lambda$ is indeed conjugate to the Connes--St{\o}rmer Bernoulli shift (abbreviated CSB shift) with weights $s,1-s$, $s(1-s)=\lambda$. For the discrete values of the index below four the entropy was computed in \cite[Prop.~5.7]{PP}. It was expected that for $\lambda>1/4$ the automorphism $\rho_\lambda$ is not a Bernoulli shift, and that it does not even leave invariant a nontrivial abelian subalgebra \cite[Remark~5.8, $1^\circ$]{PP}, \cite{Blog}. At $\lambda=1/4$ the argument used for $\lambda<1/4$ no longer applies. The value of the entropy at this endpoint, $\ln 2$, was obtained in  \cite[Example~2, p.~139]{Ch91}.

In the first part of this paper we prove that, contrary to this expectation, $\rho_\lambda$ is a CSB shift for every $\lambda$ (Theorem~\ref{ppmain}). Thus $\rho_\lambda$ always leaves invariant a Cartan subalgebra of $\widetilde R$. In particular $\rho_{1/4}$ is conjugate to the ordinary bilateral shift on the infinite tensor product of the two by two matrix algebras with their normalized traces. The conjugacy class of a PPB shift is completely determined by its entropy (Corollary~\ref{pppartner}). Every index strictly between one and four in Jones' spectrum gives the same automorphism, up to conjugacy, as precisely one index greater than four, while the shift of index four is conjugate to no other PPB shift.

We first construct, in $\S$\ref{ppparse}, a diffuse abelian algebra left invariant by $\rho_\lambda$. Starting at the site $i$, we divide the unity by $e_i,1-e_i$. We pass to the site $i+2$ on the first projection, dividing the latter by $e_{i+2},1-e_{i+2}$, and to the site $i+3$ on the second, dividing it by $e_{i+3},1-e_{i+3}$, and so on. We then consider the projection on which a given site is reached in this way and let the start tend to $-\infty$. To see that this projection has a strong limit, we average over three consecutive starts with weights proportional to $1,1,1-\lambda$. By the Markov property of the trace these averages form a bounded martingale. Since its differences tend to zero in the $2$-norm, the projections themselves converge to the same limit. We obtain a stationary partition of the integers into intervals of lengths two and three and an explicit series for the projections corresponding to the endpoints of these intervals (Remark~\ref{ppseries}).

The problem is then to complete this abelian algebra to an invariant Cartan subalgebra and to determine the equivalence relation on its spectrum together with the action of the shift. We do this by choosing matrix units on successively larger intervals. Below four we obtain the relation associated with a finite Markov chain and use the extension to Markov shifts of the isomorphism theorem of \cite{NP}, given in \cite[Thm.~7.1]{NP}. At four the diagram of the relative commutants is infinite. Here we
use the factoriality of the algebra generated by the Jones projections.
Indeed, given two minimal projections $p,p'$ at one stage, the
restrictions of the states $x\mapsto\tau(px)/\tau(p)$ and
$x\mapsto\tau(p'x)/\tau(p')$ to the center at a later stage become
arbitrarily close in norm. This, together with the fact that the
representations of $SU(2)$ have integral dimensions, enables us to identify the
relation of the Cartan subalgebra with that of the fair binary shift
($\S$\ref{four}). The main difficulty is to construct an isomorphism of the
two probability spaces under which finite changes of coordinates
correspond to each other in both directions.

The second part concerns isomorphisms $\rho$ of an arbitrary type $\mathrm{II}_1$ factor $M$ with separable predual, not necessarily hyperfinite, onto a subfactor $N$ of finite index. The main result (Theorem~\ref{main}), stated below, determines the entropies of all the inner perturbations $(\Ad u)\rho$, $u\in\U(N)$. For $M=R$ we deduce from it the solution of problem $2^\circ$ (Corollary~\ref{range}), namely
\begin{equation}\label{introinterval}
       \Ee(N\subset R)=[H(N'\cap R),+\infty].
\end{equation}
Here $N'\cap R$ is finite dimensional, and $H(N'\cap R)=\sum_i\eta(\tau(p_i))$, where $\eta(s)=-s\ln s$ and $(p_i)$ is a partition of the unity into minimal projections of $N'\cap R$.

For the Jones subfactor the connection between the two problems is particularly simple. We have, at every index (Corollary~\ref{below}),
\[
 H(\rho_\lambda)=H(\sigma_\lambda)
       =\tfrac12 H(R\mid R_\lambda)
       =\min_{u\in\U(R_\lambda)} H((\Ad u)\sigma_\lambda).
\]
Here $H(R\mid R_\lambda)$ is the relative entropy of \cite{PP}, and the first two equalities are due to Pimsner and Popa and to Choda \cite[Example~2]{Ch91}. But $H(R_\lambda'\cap R)$ is zero for $\lambda\ge 1/4$, while for $\lambda<1/4$ it equals $\eta(s)+\eta(1-s)=H(\sigma_\lambda)$. Thus, by \eqref{introinterval}, $\sigma_\lambda$ has the minimality property in $2^\circ$ precisely when the index is greater than four. In particular the inequality $H(\rho)\ge\tfrac12\ln[R:N]$, expected in \cite{Blog} for the Jones subfactors of index less than four, does not hold. In fact, of two endomorphisms of $R$ of the same index and with conjugate bilateral extensions, i.e., inducing conjugate automorphisms on the respective inductive limits, one may have the minimality property and the other not. The unilateral PPB shift of index four and the unilateral shift on the infinite tensor product of the algebras $M_2(\C)$ are of this kind. Both have entropy $\ln2$, but the least entropy of an isomorphism onto the range is zero for the first and $\ln 2$ for the second (Corollary~\ref{halves}).

We now state the result for general factors. Let $M$ be an arbitrary type $\mathrm {II}_1$ factor with separable predual and let $\rho$ be an endomorphism of $M$, $[M:\rho(M)]<\infty$. Put
\[
          D_j=\rho^j(M)'\cap M,\qquad D_\infty=\big(\bigcup_{j\ge1}D_j\big)'' .
\]
Then $\rho(D_j)\subset D_{j+1}$ and the endomorphism induced by $\rho$ on $D_\infty$ is, up to conjugacy, independent of the inner perturbation of $\rho$. We show that
\[
 \min_{u\in\U(\rho(M))} H((\Ad u)\rho)
    =H(\rho|_{D_\infty})=\lim_{j\to\infty}\frac1j H(D_j)
\]
and that every larger value, including $+\infty$, is obtained (Theorem~\ref{main}). The same assertions hold for the entropy of Connes, Narnhofer and Thirring \cite{CNT}, the two entropies being equal for the endomorphisms we construct.

In $\S$\ref{rangeproof} we deduce the result for $N\subset R$ from this last theorem. It is here that the hyperfiniteness is used. In fact $N$ is then isomorphic to $R$ and, putting $C=N'\cap R$, by a theorem of Vaes \cite[Thm.~5.1]{V} one can choose an isomorphism $\rho_0:R\to N$ so that $\rho_0^j(R)'\cap R$ is precisely the tensor product of $C,\rho_0(C),\ldots,\rho_0^{j-1}(C)$. Endomorphisms of $R$ with this property, for certain values of the index, were constructed by Huang \cite{Hu1,Hu2}. On the other hand for $\sigma_\lambda$ one has $D_\infty=R$, since $e_i\in D_{i+2}$ for all $i$. For an arbitrary $M$ we still have $H(\rho)\ge H(N'\cap M)$ for every isomorphism $\rho$ of $M$ onto $N$ (Proposition~\ref{core}).

The main point is to make the entropy of the endomorphism equal to that of its restriction to $D_\infty$. More generally, we construct in the intersection of the successive ranges an abelian algebra on which the endomorphism induces an automorphism of prescribed entropy $t$. To this end we use successive refinements of cyclic partitions of the unity. At each step we change the isomorphism only on returning to the first projection of the preceding partition. A second change, leaving the new partition fixed, is made by applying the relative freeness theorem of \cite{P14}. It gives the estimate of Proposition~\ref{sqrt} below. In general there may exist nonzero operators $x\in M$ intertwining two different powers of $\rho$, i.e., with $\rho^i(y)x=x\rho^j(y)$ for all $y\in M$ and some $i\ne j$, and these have to be taken into account as well. The computation in $\S$\ref{cut} shows that they do not increase the resulting bound $H(\rho|_{D_\infty})+t$.

The cyclic partitions so obtained belong to the intersection of the successive ranges, even for $t=0$. In $\S\S$\ref{pure} and \ref{mix} we consider the endomorphisms $\rho$ of an arbitrary $M$ for which all the relative commutants $\rho^j(M)'\cap M$ are scalar, the positive powers of $\rho$ being supposed outer if $\rho(M)=M$. By a different argument we obtain in $\S$\ref{pure} inner perturbations of $\rho$ of entropy zero which leave invariant no nonscalar abelian subalgebra (Theorem~\ref{baire}). On the other hand in $\S$\ref{mix} we obtain, for each $0\le t\le+\infty$, an inner perturbation of entropy $t$ leaving invariant a unique maximal abelian subalgebra (Theorem~\ref{masa}). We apply these results to automorphisms of the factors of the free groups. In particular, in the outer class of the free shift one obtains, for each $0\le t\le+\infty$, an ergodic automorphism of entropy $t$ leaving invariant a unique maximal abelian subalgebra. The free shift itself has entropy zero and leaves invariant no nonscalar abelian subalgebra \cite{S1}. For $2\le r<\infty$ we obtain automorphisms of $L(\F_r)$ with these two properties in the outer class of the automorphism which takes a free generator $a$ into $ab$ and fixes the others, $b$ being another generator (Corollary~\ref{fg}).

\partproof{AI statement}
The ideas on which the two parts of this paper are based are due to the authors. For the results in the first part, the starting point was the idea of constructing a projection whose translates under the PPB shift commute pairwise and generate a diffuse abelian algebra. For $\lambda>1/4$ no such invariant algebra was expected to exist. The authors proposed obtaining this projection as a strong limit of sums of products of Jones projections and their complements, with indices at least two apart in each product; it is the projection of Lemma~\ref{ppcouple}.

The principle behind the entropy results is that classical independence generates entropy, whereas free independence can suppress it. Inspired by St{\o}rmer's estimate \cite[Lemma~8.2]{St} and Choda's free product formula \cite[Thm.~4.1]{Ch96}, the authors proposed exploiting this principle through Popa's asymptotic freeness theorem \cite[Thm.~4.3]{P14}.

Starting from these ideas, the proofs were developed with the extensive assistance of OpenAI's ChatGPT. Two of their main mechanisms came out of this work. In the first part, it is the construction of compatible matrix units on successively larger random intervals, by which the invariant abelian algebra is enlarged to an invariant Cartan subalgebra and the equivalence relation of the latter is identified with that of a Markov or Bernoulli shift ($\S\S$\ref{ppcartansec}--\ref{four}). In the second part, it is the application of the relative freeness theorem to a diagonal inclusion involving several iterates of the endomorphism simultaneously, which eliminates the unwanted entropy while preserving the prescribed dynamics on an invariant abelian algebra (Proposition~\ref{sqrt}). ChatGPT was also used in refining and checking the proofs and in preparing the exposition. Anthropic's Claude Opus was used to check the proofs and to refine the exposition. The authors take full responsibility for the mathematical content.

\division{I. The classification of the Pimsner--Popa Bernoulli shifts}
\section{The bilateral shift}\label{ppstatement}

Throughout this part we denote $\widetilde R$ by $R$. Write $\alpha=\lambda^{-1}$ and $\delta=\alpha^{1/2}$. By Jones' theorem \cite{J} the values to consider are
\begin{equation}\label{ppindices}
           \alpha=4\cos^2(\pi/n),\quad n=4,5,\ldots,\qquad\text{and}\qquad \alpha\ge4 .
\end{equation}
Put $h_2(s)=\eta(s)+\eta(1-s)$, and let
\begin{equation}\label{ppbval}
 b(\alpha)=\begin{cases}
 \tfrac12\ln \alpha,& \alpha\le4,\\
 h_2(s),& \alpha>4,\quad s(1-s)=\alpha^{-1},\quad 0<s<1/2 .
 \end{cases}
\end{equation}

We recall the description of the CSB shifts by equivalence relations \cite{CS,NP}. For a finite probability vector $p=(p_i)$ with positive entries put $H(p)=\sum_i\eta(p_i)$, and consider the product space $X_p=\{(x_j)_{j\in\Z}\}$ whose coordinates are independent and take the value $i$ with probability $p_i$. Let $\Rr_p$ be the relation in which $x\sim y$ if there is a finite interval $K$ with $x_j=y_j$ for $j\notin K$ and $\prod_{j\in K}p_{x_j}=\prod_{j\in K}p_{y_j}$. We call $\Rr_p$ the equal-product relation. For a countable measured equivalence relation $\mathcal S$ we denote by $L(\mathcal S)$ its von Neumann algebra, taken always without cocycle, and call diagonal of $L(\mathcal S)$ the algebra of bounded functions on the base. An automorphism of the base preserving $\mathcal S$ gives an automorphism of $L(\mathcal S)$, its canonical lift. Put $R_p=L(\Rr_p)$, let $D_p$ be its diagonal and $\theta_p$ the canonical lift of the translation taking the coordinate at $j$ to $j+1$. The opposite convention for the translation gives $\theta_p^{-1}$, which is carried to $\theta_p$ by reversing the coordinates.

\begin{theorem}\label{ppmain}
Let $\alpha$ be as in \eqref{ppindices} and $R=\{e_i\mid i\in\Z\}''$. Then $H(\rho_\lambda)=b(\alpha)$ and there exists a $\rho_\lambda$-invariant Cartan subalgebra $A\subset R$ such that for every finite probability vector $p$ with $H(p)=b(\alpha)$ there is a trace-preserving isomorphism of $R$ onto $R_p$ carrying $A$ onto $D_p$ and $\rho_\lambda$ into $\theta_p$,
\[
                   (R,A,\rho_\lambda)\simeq (R_p,D_p,\theta_p).
\]
In particular for $\alpha\ge4$ one can take $p=(s,1-s)$ with $s(1-s)=1/\alpha$, including $s=1/2$ for $\alpha=4$.
\end{theorem}

\begin{corollary}\label{pppartner}
Two PPB shifts are conjugate if and only if their entropies are equal. On $[4,+\infty)$ the index is a complete invariant. Each discrete index $1<\alpha<4$ gives a PPB shift conjugate to that for the unique index $1/[s(1-s)]>4$ determined by $0<s<1/2$, $h_2(s)=\tfrac12\ln \alpha$.
\end{corollary}
\begin{proof}
Apply Theorem~\ref{ppmain} with the same $p$ for two shifts of equal entropy. The statements concerning the index follow from the strict monotonicity of $h_2$ on $(0,1/2)$ and $h_2(1/2)=\ln 2$.
\end{proof}

In all cases the equality $H(\rho_\lambda)=b(\alpha)$ follows from the conjugacy, since $H(\theta_p)=H(p)$ by \cite{CS}. For $\alpha>4$ the automorphism $\rho_\lambda$ is conjugate to $\theta_{(s,1-s)}$ by \cite[Cor.~5.6]{PP}, and we take for $A$ the inverse image of $D_{(s,1-s)}$. For the other vectors $p$ with $H(p)=h_2(s)$ one applies \cite[Thm.~1.1]{NP}, by which CSB shifts of the same entropy are conjugate by isomorphisms carrying the diagonals onto each other. Thus we have to prove the theorem for $\alpha\le4$. The construction in $\S$\ref{ppparse} works at every index. In $\S$\ref{ppcoeff} we deduce from it a description of $R$ for $\alpha\le4$. We then treat the case $\alpha<4$ in $\S\S$\ref{ppbalance}--\ref{ppfinish} and the case $\alpha=4$ in $\S$\ref{four}.

\section{An abelian algebra invariant under the shift}\label{ppparse}

In this section the index is arbitrary. We construct projections $B_i\in R$, $i\in\Z$, which commute and are permuted by the shift, and which describe a random partition of $\Z$ into intervals of lengths two and three. For $\alpha\le4$ the abelian algebra they generate will be contained in the Cartan subalgebra of Theorem~\ref{ppmain}.

Put $\rho=\rho_\lambda$, $\beta=(3-\lambda)^{-1}$ and, in this section only, $q=1-\lambda$, so that $\beta=(2+q)^{-1}$. Regard $e_i$ as a projection on strands $i,i+1$. On the strands $[a,b)$ put $\alg_{a,b}=W^*(e_a,\ldots,e_{b-2})$, interpreted as scalars for fewer than two strands. We use the Markov rule
\[
       \tau(e_j x)=\lambda\tau(x)\qquad(x\in W^*(e_k:k>j))
\]
and its reflection.

Let $a\in\Z$ and divide the unity by $e_a,1-e_a$. On $e_a$ we place a short tile $\st$, which occupies the two sites $a,a+1$, and pass to $a+2$. On $1-e_a$ we place a long tile $\ltile$, which occupies the three sites $a,a+1,a+2$, and pass to $a+3$. We repeat this at the new site, and so on. We call \emph{boundaries} the sites $c$ at which a tile begins, and \emph{test} at $c$ the corresponding projection, $e_c$ or $1-e_c$. The \emph{physical length} of a word $u$ in the letters $\st,\ltile$ is the number of sites it occupies when its tiles are placed one after the other. For such a word placed at $a$ let $P_u$ be the product of its tests. These commute, since their indices differ by at least two, so $P_u$ is a projection. If neither of the words $u,v$, both placed at $a$, begins with the other, let $c$ be the first boundary at which they have different tiles. Then $e_c$ is a factor of one of $P_u,P_v$ and $1-e_c$ of the other, and $e_c$ commutes with all the other tests of both words, so that $P_uP_v=0$. For $i\ge a$ let $B_i^a$ be the sum of $P_u$ over the words $u$ of physical length $i-a$ placed at $a$. By the above, for a fixed $a$ the $B_i^a$, $i\ge a$, are commuting projections. We regard $B_i^a$ as the event that the site $i$ is reached, i.e., that it is a boundary, when one starts at $a$.

\begin{lemma}\label{ppcouple}
As $a\to-\infty$, $B_i^a$ converges strongly and in $L^2$ to a projection $B_i\in W^*(e_j:j\le i-2)$. The $B_i$ commute, $\rho(B_i)=B_{i+1}$ and $\tau(B_i)=\beta$.
\end{lemma}
\begin{proof}
Fix $i$ and put $P_n=B_i^{i-n}$ for $n\ge0$, $P_n=0$ for $n<0$. Splitting at the first test gives $P_0=1$ and
\[
           P_n=e_{i-n}P_{n-2}+(1-e_{i-n})P_{n-3}\qquad(n\ge1).
\]
We average over three consecutive starts, with the following weights. The first boundary at or after a given site is at distance $0$ or $1$ if the site is in a short tile, and at distance $0$, $2$ or $1$ if it is in a long one. As the distance $2$ occurs only in a long tile, and $\tau(1-e_c)=q$, this suggests the weights $1,1,q$. Thus put
\[
       M_n=P_n+P_{n-1}+qP_{n-2},\qquad X_j=e_j-\lambda 1 .
\]
Then $M_0=M_1=1$ and
\begin{equation}\label{ppincrement}
       M_n-M_{n-1}=X_{i-n}(P_{n-2}-P_{n-3})\qquad(n\ge2).
\end{equation}
By the Markov rule this difference is orthogonal to $\alg_{i-n+1,i}$, which contains all preceding terms. Thus $(M_n)$ is a martingale of trace one. Since $0\le M_n\le 2+q$, its orthogonal differences are square summable. The same rule gives
\[
       \|M_n-M_{n-1}\|_2^2=\lambda q\,\|P_{n-2}-P_{n-3}\|_2^2.
\]
Consequently $\|P_n-P_{n-1}\|_2\to0$. Since $\beta^{-1}=2+q$ is the sum of the weights in $M_n$, it follows that $P_n-\beta M_n\to0$ in $L^2$. This proves convergence and the trace formula. On bounded sets $L^2$ convergence gives strong convergence, hence the limit is a projection. Taking a common start for two sites proves commutation, and translation gives covariance.
\end{proof}

We interpret $B_i$ as the event that $i$ is a boundary. The distance between two successive boundaries is two or three, since this holds on each fixed interval for every sufficiently early start. We thus obtain a random tiling of $\Z$ by the tiles $\st,\ltile$. If $u$ is a word of physical length $b-a$, then $B_aP_u$ is the event that $a$ is a boundary and that the tiling is given on $[a,b)$ by $u$. In particular $B_aP_u\le B_b$. Moreover
\begin{equation}\label{pprestart}
     B_aB_j=B_aB_j^a\quad(j\ge a),\qquad
     B_aB_{a+2}=B_ae_a .
\end{equation}
Indeed these identities hold on reaching $a$ from any earlier start and pass to the limit. Since $B_a$ uses only tests with indices at most $a-2$, the Markov rule gives, for $y\in W^*(B_j:j\le a)$,
\[
        \tau(y B_aP_u)=\tau(y B_a)\lambda^{\#\st(u)}q^{\#\ltile(u)} .
\]
Thus at a boundary the successive lengths are independent of the past and have product law with weights $\lambda,q$. Write $(\Omega,\mu)$ for this stationary tiling.

\begin{corollary}\label{ppabelian}
The shift preserves the diffuse abelian algebra $D=W^*(B_i:i\in\Z)=L^\infty(\Omega,\mu)$.
\end{corollary}
\begin{proof}
By the preceding formula every prescribed infinite sequence of tiles on the right of a boundary has probability zero, so that $D$ is diffuse. We note for later use the following description of the shift on $D$. For $i\in\Z$ consider the distance from $i$ to the first boundary $j\ge i$. These distances take the values $0,1,2$ and generate the same algebra as the $B_i$. By the independence of the successive lengths they form a stationary Markov chain, which passes from $0$ to $1$ with probability $\lambda$ and to $2$ with probability $q$, from $2$ to $1$ and from $1$ to $0$.
\end{proof}

\begin{remark}\label{ppseries}
In the notation of Lemma~\ref{ppcouple}, summing \eqref{ppincrement} gives
\[
       B_i=\beta\left(1+\sum_{m\ge0}X_{i-m-2}(P_m-P_{m-1})\right),
\]
the series converging strongly, since its partial sums are $\beta M_n=E_{\alg_{i-n,i}}(B_i)$.
\end{remark}

\section{The algebra of finite replacements}\label{ppcoeff}

From now on until the end of Part I we suppose $\alpha\le4$. In this section we describe $R$ by means of the tiling of $\S$\ref{ppparse} and of the finite changes of the tiling, each such change having as coefficients the morphisms between two tensor powers of a fixed object $Y$ (Proposition~\ref{ppreplacement}).

\partproof{Objects and traces}
We use the semisimple Temperley--Lieb--Jones $C^*$-tensor category $\Cat$ at $\delta$, with its positive categorical trace $\Tr$ \cite[Section 2.4]{AE}. For $\alpha<4$ put $k=n-2$. The simple objects are $V_0=\one,V_1=X,\ldots,V_k$. Put $d_a=\dim V_a=\sin((a+1)\pi/n)/\sin(\pi/n)$. The $V_a$ are self-dual and
\[
 X V_a=V_{a-1}\oplus V_{a+1}
\]
with out-of-range terms omitted. Juxtaposition denotes tensor product. The projections of $X^m$ onto the copies of $\one$ in two neighboring factors satisfy the Jones relations and generate $\End(X^m)$, and $\delta^{-m}\Tr$ is their Markov trace. Since the relations and the trace determine the algebra, $\alg_{a,b}$ is identified with $\End(X^{b-a})$, the addition of a strand on the right or on the left corresponding to the inclusion $x\mapsto x\otimes1$ or $x\mapsto1\otimes x$. Thus $e_i$ selects the copy of $\one$ in $X^2=\one\oplus V_2$ on the strands $i,i+1$. Fix isometries onto both summands, the same at every site.

At $\alpha=4$ use the corresponding concrete model with $X=\C^2$ the defining representation of $SU(2)$, and $V_a=\operatorname{Sym}^a X$, $a=0,1,\ldots$. The same fusion rule holds, with $d_a=a+1$. If $s_i$ denotes the interchange of the two neighboring tensor factors, then $e_i=(1-s_i)/2$ is their antisymmetric projection. The normalized partial trace over the last factor gives $1/4$ on this projection, and compression of either neighboring projection to its range gives $1/4$ times the identity there. Thus these operators give the Jones relations and the Markov trace. The interchanges generate $\End_{SU(2)}(X^m)$ by Schur--Weyl duality, since scalar unitaries do not affect the commutant. In particular the above identification is valid here as well, with the ordinary tensor inclusions at both ends. Fix the same unit vector in the antisymmetric line at every site.

In both cases the trace is multiplicative on disjoint strand intervals, by the tensor trace formula. A short tile carries $\one$, and a long tile carries
\[
 Y=V_2X,\qquad D_Y=\dim Y=\delta^3-\delta=(1-\lambda)\delta^3>1 .
\]
We suppress the associativity and unit identifications. For a word $u$ of physical length $L$ with $m(u)$ long tiles let $I_u:Y^{m(u)}\to X^L$ be the tensor of these tile isometries, using $V_2\hookrightarrow X^2$ tensored with $1_X$ on a long tile. Then
\begin{equation}\label{ppelementweight}
 I_u I_u^*=P_u,\qquad w(u)=\tau(P_u)=\delta^{-L}D_Y^{m(u)} .
\end{equation}

\partproof{The algebra over the tiling}
Let $\Tt$ be the equivalence relation on $\Omega$ given by the finite changes of the tiling. Thus two tilings are equivalent if they coincide outside an interval $[a,b)$ whose endpoints are boundaries of both. A pair of equivalent tilings will be called an arrow, or a finite change, from the first tiling to the second. If $u,v$ are words of the same physical length $b-a$, the replacement of $u$ by $v$ on $[a,b)$ is a partial isomorphism of $\Omega$ with graph in $\Tt$, and by \eqref{ppelementweight} it multiplies the measure by $D_Y^{m(v)-m(u)}$. In particular $\mu$ is quasi-invariant under $\Tt$. To this replacement we associate the operators
\begin{equation}\label{ppelement}
 F\in\Hom(Y^{m(u)},Y^{m(v)}),\qquad
 [v,F,u]_a=B_a I_v F I_u^*\ \in R .
\end{equation}
We call $F$ the coefficient of $[v,F,u]_a$ at the arrows which belong to the graph of the replacement. At all the other arrows its coefficient is zero. More generally we consider the products $[v,F,u]_af$, $f\in D$, the coefficient at an arrow of the graph with source $\omega$ being now $f(\omega)F$. If the interval $[a,b)$ is enlarged by adding the same words to $u$ and $v$ on the left and on the right, then on the corresponding event the coefficient $F$ is replaced by $1\otimes F\otimes1$, with identities on the tensor powers of $Y$ given by the long tiles added on either side. By the coefficients over an arrow we mean the elements of the algebraic direct limit of the spaces $\Hom(Y^{m(u)},Y^{m(v)})$ under these embeddings. The coefficient of a finite sum of operators at an arrow is the sum of their coefficients in this space.

\begin{proposition}\label{ppreplacement}
The operators \eqref{ppelement}, multiplied on the right by elements of $D$, generate $R$. The coefficient of a product of two such operators at an arrow is the sum, over the intermediate tilings, of the compositions of their coefficients, taken on a common interval. The coefficient of the adjoint is $F^*$ at the reversed arrow. The trace of a finite sum of such operators is the integral over $\Omega$ of $\Tr(F)/D_Y^{m(u)}$, where $F\in\End(Y^{m(u)})$ is its coefficient at the identity arrow of a tiling and $u$ is the word of this tiling on the interval on which $F$ is given. The sum is zero only if its coefficients vanish almost everywhere. Finally $\rho([v,F,u]_a)=[v,F,u]_{a+1}$.
\end{proposition}
\begin{proof}
Let $T$ replace $u$ by $v$ on $[a,b)$ and put $x=[v,F,u]_a$. Its source and range are supported by $B_aP_u$ and $B_aP_v$. On these events the interior indicators are prescribed. The indicators $B_j$ for $j\le a$ commute with $\alg_{a,b}$, and for $j\ge b$ we may replace $B_j$ on both events by $B_j^b$ by \eqref{pprestart}. These too commute with $\alg_{a,b}$. Thus
\[
                f x=x(f\circ T)\qquad(f\in D),
\]
first for the indicators $B_j$, then for the algebra they generate and by normality for all $f$, taking $f\circ T=0$ off the source.

On enlarging the interval by fixed common words one multiplies by their range projections on the outside, giving exactly the stated identity tensors. For any finite list of composable arrows there are common boundaries enclosing all the changes, since far to either side all the tilings agree. Partition according to these boundaries and the intervening words. On each piece the intermediate isometries cancel by $I_u^* I_u=1$, and incompatible intermediate words are orthogonal. This proves the multiplication and adjoint assertions.

For $u\ne v$ the source and range are orthogonal. For $u=v$, the trace of \eqref{ppelement} restricted by an exterior cylinder equals the measure of the source cylinder times $\Tr(F)/D_Y^{m(u)}$, by the tensor trace on the three regions. Approximation gives the formula for arbitrary measurable restrictions. In particular, on a single partial-bijection graph with source $E$ the squared $L^2$ norm is
\begin{equation}\label{ppnorm}
   \int_E \frac{\Tr(F(x)^* F(x))}{D_Y^{m(u(x))}}\,d\mu(x).
\end{equation}
Disjoint graphs are orthogonal in this formula, since their cross product has zero diagonal. For a finite sum, refine the graphs into disjoint pieces and add the coefficients on each overlap after common enlargement. The normalized traces are compatible with all enlargements. This proves faithfulness and justifies countable refinements by $L^2$ sums. On a single partial-bijection graph with uniformly bounded coefficient norms, disjoint restrictions also sum strongly, since both their source and their range supports are orthogonal.

For generation take $x$ supported on $[l,r)$ and $a\le l<r\le b$. Expanding $B_aB_b$ into word events on $[a,b)$ gives
\[
       B_aB_b\,x\, B_bB_a=\sum_{u,v}[v,I_v^*x I_u,u]_a ,
\]
where $x$ is extended by identities. Approximating $B_0$ locally and translating gives $[B_j,x]\to0$ in $L^2$ and $\tau(yB_j)\to\beta\tau(y)$ for every local $y$ as $|j|\to\infty$, by distant commutation and the tensor trace. Thus $B_j\to\beta1$ weakly. Letting first $b\to+\infty$ and then $a\to-\infty$, the left side tends weakly first to $\beta B_ax$ and then to $\beta^2x$. This proves generation. The last assertion holds since $\rho(B_a)=B_{a+1}$ and the isometries are the same at every site.
\end{proof}

We will use this description also after changes of coordinates. A measure-preserving isomorphism of the bases carrying one relation onto the other, together with a measurable family of linear bijections of the coefficient spaces preserving composition, adjoints, enlargement and normalized traces, induces an isomorphism of the von Neumann algebras. Indeed, over an identity arrow these bijections are $*$-isomorphisms of increasing unions of finite dimensional algebras, hence isometric, so that by $\|F\|^2=\|F^*F\|$ they preserve the operator norm of any coefficient. Thus bounded graph operators correspond to bounded graph operators. By \eqref{ppnorm} we obtain on their dense span an isometry intertwining the left actions, and the inverse gives surjectivity. It suffices to use cofinal intervals for each finite family of arrows. All partitions into finite descriptions below are countable and measurable. We work on invariant conull sets, discarding the saturations of null sets under the countably many nonsingular substitutions and translations.

\section{Balanced replacements and nested intervals}\label{ppbalance}

In this section and in the next three we assume $\alpha<4$, with $k=n-2$ as above.
The argument is as follows. By $\S$\ref{ppcoeff} a finite change of the
tiling multiplies the measure by a power of $D_Y$, the exponent being
the change in the number of long tiles. In this section we give
signs to the long tiles and change the coordinates so that only those finite
changes remain which preserve the total sign. The tiling is then divided
into nested intervals, called first-return blocks, and each finite change
takes place inside such a block. In $\S$\ref{ppcartansec} we diagonalize the coefficient
spaces on the blocks and obtain the Cartan subalgebra $A$, together with a
description of its equivalence relation by labels on the blocks. In
$\S$\ref{pppath} we replace the labels by a stationary path on a finite
graph, with one edge for each positive long tile. The tiling and the path
form a finite Markov shift, to which we apply in $\S$\ref{ppfinish} the isomorphism
theorem for Markov shifts \cite[Thm.~7.1]{NP}. At $\alpha=4$ the argument of $\S$\ref{ppcartansec} will be applied to a different
family of intervals, starting directly from $\S$\ref{ppcoeff}.

\partproof{Markers}
Mark every occurrence of either word
\[
            U=\st\st\st\ltile\ltile\ltile,\qquad
            V=\st\st\ltile\st\ltile\ltile .
\]
Both have length $15$ in physical sites and weight $\lambda^3(1-\lambda)^3$. No nonempty proper suffix of either is a prefix of either. The tiles from the beginning of a marker up to the beginning of the next marker form a word which we call a \emph{package}. Thus the tiling is divided into packages, each beginning with $U$ or $V$. Under the law conditioned on a package beginning at zero, the successive packages in both directions are independent and identically distributed, the probability of a package $P$ being the product $w(P)$ of the weights of its tiles. Indeed, let $c=2\lambda^3(1-\lambda)^3$ be the probability that a marker begins at a given boundary. Since distinct occurrences of the markers are disjoint, the first packages on the right of a boundary at zero are $P_1,\ldots,P_l$ precisely when the tiles on the right of zero are those of $P_1\cdots P_l$ followed by a marker. This has probability $w(P_1)\cdots w(P_l)\,c$, and division by the probability $c$ of a marker at zero gives the product law. The same computation applies to a list extending to the left of zero. The mean length of a package is finite, as is seen by testing disjoint words of six tiles. Thus the stationary law of the tiling is the suspension of the product law of the packages, each package occupying its physical length. A finite change of the tiling is a finite change of the sequence of packages and conversely, since far away on both sides the markers are the same.

Give the long tiles in each package alternating signs, starting with $+$ for $U$ and $-$ for $V$. Write $m(P)$ for the number of long tiles in a package $P$, $o(P)$ for the number of positive ones and $h(P)$ for the sum of the signs of all long tiles. Thus
\begin{equation}\label{ppheight}
 h(P)=2o(P)-m(P)\in\{-1,0,1\},\qquad
 h(P)\equiv m(P)\equiv |P|\pmod 2 ,
\end{equation}
where $|P|$ denotes physical length. Exchanging $U$ and $V$ at the beginning of a package gives again a package, since distinct occurrences of markers are disjoint. This exchange preserves the package law and reverses the signs. Each of $1,-1$ has positive probability, since $U,V$ themselves occur as complete packages. Hence the partial sums at package boundaries form a two-sided symmetric walk, with possible holding steps.

Consider a finite change, i.e., an element of $\Tt$. The two tilings have common package boundaries far away on both sides. We say that the change is \emph{balanced} if the sum of $h$ over the packages between two such boundaries is the same for the two tilings. This does not depend on the boundaries chosen. The balanced changes form an equivalence relation $\Tt_0\subset\Tt$. We show that $\Tt$ becomes $\Tt_0$ after a change of the coordinates of the tiling.

\begin{lemma}\label{ppphase}
There is a measure-preserving automorphism $\Phi$ of the tiling space commuting with physical translation and carrying $\Tt$ onto $\Tt_0$. It preserves every physical package boundary and the number of long tiles within each package.
\end{lemma}

\begin{proof}
We regard the tiling as a stationary tiling with independent tiles, in the
sense of \cite[Section~2]{NP}, the tiles being now the packages $P$, with the
lengths $|P|$ and the weights $w(P)$. For a finitely supported integral change
$z$ of the package counts put
\[
 L=\{z:\textstyle\sum_P |P|z_P=0\},\qquad C(z)=\sum_P h(P)z_P,\qquad
 v=\mathbf e_U-\mathbf e_V .
\]
On passing to distant common package boundaries, the
relations denoted by $E(L)$ and $E(L\cap\ker C)$ in \cite{NP} are $\Tt$ and
$\Tt_0$. The two packages $U,V$ have equal weight, the same length and
three long tiles each. In particular $v\in L$, and $v$ preserves the
products of the weights. By \eqref{ppheight},
$C(z)\equiv\sum_P|P|z_P\pmod2$, and this sum is zero for $z\in L$, while $C(v)=2$, so that
$C(L)=C(v)\Z$. Thus the hypotheses of \cite[Lemma~9.2]{NP} are satisfied. (The
changes in $\Tt$ need not preserve the products of the weights, so that
\cite[Lemma~2.1]{NP} does not suffice.) This lemma gives an automorphism $\Phi$
which commutes with translation and carries $\Tt$ onto $\Tt_0$. As its proof
shows, $\Phi$ only replaces some of the packages $U$ by $V$ and some of the
packages $V$ by $U$, at the same places. It therefore preserves all the
indicated boundaries and numbers of long tiles.
\end{proof}

It follows that $R$ has the description of Proposition~\ref{ppreplacement} with $\Tt_0$ in place of $\Tt$. Indeed, given an arrow of $\Tt$ from $\omega$ to $\omega'$ and a coefficient $F$ over it, choose an interval between common package boundaries which contains the interval of $F$, the change from $\omega$ to $\omega'$ and the change from $\Phi(\omega)$ to $\Phi(\omega')$. By Lemma~\ref{ppphase} this interval contains the same number of long tiles for $\omega$ and for $\Phi(\omega)$, and similarly for $\omega'$ and $\Phi(\omega')$. We may thus attach the same morphism $F$ to the arrow from $\Phi(\omega)$ to $\Phi(\omega')$, identifying the factors $Y$ in their order. On a larger interval of this kind one adds the same identities on both sides, so that this correspondence is well defined. It is compatible with compositions, adjoints and traces, since for a finite family of arrows the interval can be chosen common to all of them, and its inverse is obtained in the same way from $\Phi^{-1}$. It also commutes with $\rho$, since $\Phi$ commutes with translation. Note that the two tilings of a balanced change may still have different numbers of long tiles.

\partproof{First returns}
Read the package increments $h$ in order. A zero step is a block by itself. Each up-step and its first return to the old height form a block comprising both endpoint packages and all packages between them. Its children are the maximal blocks strictly inside it, in their natural order. These children partition its interior. Blocks are disjoint or nested, and we regard them as the nodes of a tree, speaking accordingly of leaves, subtrees, ancestors and descendants. Recurrence in both directions gives every down-step a partner and puts every finite interval inside arbitrarily large blocks.

More precisely, condition on a package boundary at the origin, set $S_0=0$ there and let $S_{i+1}-S_i$ be the increment of package $i$. The intervals of packages
\begin{equation}\label{pparcs}
  [a_j,b_j),\qquad a_j=\max\{i<0:S_i=-j\},\qquad
  b_j=\min\{i>0:S_i=-j\},\qquad j\ge1 ,
\end{equation}
are nested first-return blocks exhausting the line. The same holds simultaneously at every package boundary for the stationary law, by translation and countability. Given finitely many $\Tt_0$-related tilings, normalize their heights to agree on the common left tail. They agree on the common right tail by balance. At sufficiently low levels their enclosing blocks therefore have the same physical endpoints and the same endpoint packages. All exterior subtrees and the arrangement of higher ancestors then agree. Indeed, collapsing a common enclosing block to a single zero step leaves identical exterior walks. This uses the physical locations of the boundaries, allowing the package numbering to differ on the two tails.

Write $m(B),o(B)$ for the sums of the respective counts over a block. Since its total increment is zero, $m(B)=2o(B)$. Set
\[
                  Z=Y^2,\qquad \Delta=\dim Z=D_Y^2 .
\]
On replacing a complete block $B$ by $B'$ with common exterior, the base measure ratio is
\begin{equation}\label{ppratio}
              D_Y^{m(B')-m(B)}=\Delta^{o(B')-o(B)} .
\end{equation}
Since every finite interval is contained in a first-return block, and the same block can be chosen for a finite family of $\Tt_0$-related tilings, we may from now on give all the coefficients over $\Tt_0$ on such blocks. This is compatible with the above transport by $\Phi$, which preserves the boundaries of the packages. If the finite change obtained by $\Phi^{-1}$ extends beyond the block, one first enlarges the block.

\section{Matrix units on the first-return blocks}\label{ppcartansec}

We now choose bases of matrix units in the coefficient spaces, compatible with the inclusion of a block in a larger one. The tilings labeled by the diagonal matrix units form a space with an equivalence relation, whose von Neumann algebra is $R$ and whose diagonal is the Cartan subalgebra $A$ we look for (Proposition~\ref{ppcartan}).

The construction is by induction from smaller to larger blocks. To each block we shall attach a simple object $V_c$, $c\in\{0,1,\ldots,k\}$, and call $c$ the type of the block. For a block $B$ whose children have the types $a_1,\ldots,a_s$, in their order, form the object
\begin{equation}\label{ppnode}
 W_B=
 \begin{cases}
 Y^{m(P)}, & B\text{ is a single zero package }P,\\
 Y^{m(P)} V_{a_1}\cdots V_{a_s}Y^{m(Q)},
     & B\text{ has endpoint packages }P,Q .
 \end{cases}
\end{equation}
The second case allows $s=0$. By \eqref{ppheight}, $m(P)$ is even in the first case and $m(P),m(Q)$ are odd in the second. Since $Y$ has only odd summands, every type appearing here as a child type or as a simple summand of $W_B$ is even, inductively by the parity of the fusion rule. Write $J=\{0,2,\ldots,2\lfloor k/2\rfloor\}$.

For each ordered expression in \eqref{ppnode} fix a decomposition of $W_B$ into simples, with isometries $j:V_c\to W_B$ for the individual copies. We call a choice of such a copy a \emph{channel}, and $c$ its type. Use the same choices whenever the displayed data agree, independently of the interiors of the children. A \emph{complete labeling} $F$ of $B$ is the choice of a channel at $B$ and at each of the blocks contained in $B$, the channel at each block being a copy in the object \eqref{ppnode} formed with the types already chosen at its children. (From now on $F$ no longer denotes a coefficient.) Composing the corresponding isometries gives
\[
                     i_F:V_c\longrightarrow Y^{m(B)},
\]
where $c$ is the type at the root. Thus $i_F=(1\otimes i_{F_1}\otimes\cdots\otimes i_{F_s}\otimes1)j$ if $j$ is the channel at the root and $F_1,\ldots,F_s$ are the labelings of the children, the exterior identities being those of $Y^{m(P)}$ and $Y^{m(Q)}$. Induction gives $i_F^*i_G=0$ for distinct labelings of a fixed block, and $\sum_F i_Fi_F^*=1$. For two blocks $B,B'$ the maps $i_{F'}i_F^*$, over all labelings with equal root type, form a basis of $\Hom(Y^{m(B)},Y^{m(B')})$.

Conditional on a tiling, choose channels from the leaves upwards, using independent random variables at different nodes. Given the child types, each copy of type $c$ has probability $d_c/\dim W_B$. All nodes have finite subtrees, so these choices are well defined. For a complete labeling of a block with root type $c$, cancellation of child dimensions gives
\begin{equation}\label{ppweight}
        \Prob(F\mid\text{tiling})=\frac{d_c}{D_Y^{m(B)}}
                                =\frac{d_c}{\Delta^{o(B)}} .
\end{equation}

Denote the resulting space and measure by $(\widehat\Omega,\widehat\mu)$. Its points are the tilings in which every block is labeled by a channel. Define $\widehat{\Tt}$ as follows. Two labeled tilings are equivalent if there are blocks $B$ and $B'$, in the first and in the second respectively, with the same physical endpoints, such that the tilings coincide outside these blocks, the types of $B$ and $B'$ are equal, and the labels of all the blocks not contained in $B$, respectively $B'$, are the same. This makes sense, since the blocks not contained in $B$, respectively $B'$, have the same endpoints in the two tilings. Indeed the packages outside $B,B'$ are the same, and the sum of $h$ over each of $B,B'$ is zero. In particular the two tilings are related by a balanced finite change. The labels inside $B,B'$, including the channels at $B$ and $B'$ themselves, may be different. If this holds for $B,B'$, it holds for the larger blocks containing them. It follows that $\widehat{\Tt}$ is a countable equivalence relation.

\begin{proposition}\label{ppcartan}
The relation $\widehat{\Tt}$ preserves $\widehat\mu$. There is a trace-preserving isomorphism
\[
       (R,\rho)\simeq
       \big(L(\widehat{\Tt}),\text{canonical lift of translation}\big).
\]
In particular, the inverse image of its diagonal is a $\rho$-invariant Cartan subalgebra containing $D$.
\end{proposition}
\begin{proof}
For a base replacement $B\to B'$ the ratio in \eqref{ppratio} cancels the ratio of the probabilities in \eqref{ppweight} for any two complete labelings of common root type. The conditional distributions outside are identical, first on finite cylinders of ancestors and exterior subtrees and hence on the $\sigma$-algebra they generate. Indeed, the exterior subtrees use independent variables, and the only information from the changed subtree used at the next ancestor is its root type. This proves measure preservation.

Over the specified base replacement send $i_{F'}i_F^*$ to the characteristic function of the partial graph changing $F$ to $F'$, with all exterior and ancestor data kept. We need the following enlargement formula. For a common parent, denote its exterior tensor factors on the two sides of the distinguished child by $T_-,T_+$. They include the parent's own endpoint factors and the siblings. Then
\begin{equation}\label{ppmatrix}
  1_{T_-}\otimes i_{F'}i_F^*\otimes1_{T_+}
      =\sum_{\mathbf H,j} i_{(F',\mathbf H,j)}
                               i_{(F,\mathbf H,j)}^* .
\end{equation}
Here $\mathbf H$ ranges over complete labelings of the siblings and $j$ over the parent channels for those sibling types and the common distinguished type. To check \eqref{ppmatrix}, sum first over $j$ using $\sum_j jj^*=1_{W_{\rm parent}}$. This is a single resolution of the identity on the two sides because the changed child has the same type. Summing over the sibling resolutions gives the left side, with the endpoint tensors untouched. The right side is precisely the disjoint partition of the partial graph by the additional labels. In particular no scalar multiplier is introduced on passing to a larger block.

For any product choose a common enclosing block for its finitely many intermediate base points. On a fixed block composition and reversal of graphs agree with multiplication and adjoint of the matrix units. The normalized trace of $i_Fi_F^*$ is \eqref{ppweight}, and the off-diagonal units have trace zero. These assertions apply on measurable restrictions of each base graph by partitioning according to the finite block data. On a single such piece the morphism norm is the maximum of the ordinary matrix norms on the multiplicity spaces of its root types. This also bounds the norm of the image acting on the label spaces. Pieces of one base partial bijection have mutually orthogonal source and range supports, so the bounded sums converge strongly.

It follows that the graph assignment preserves the trace of every word in the indicated operators and their adjoints. The operators generate $R$ by Proposition~\ref{ppreplacement} and the basis property on each common block. The image contains the base functions and the projections onto finite labeling events, by enclosing finitely many nodes in a block and summing its diagonal units. Thus it generates the whole diagonal. Every arrow of $\widehat{\Tt}$ belongs to one of countably many of the displayed graphs, and the diagonal supplies their measurable restrictions. This proves generation of the relation algebra. The tracial GNS representations now give the asserted normal isomorphism. All choices are translation covariant, and the diagonal of the untwisted countable measured relation is Cartan \cite{FM}.
\end{proof}

\section{A stationary path on the positive long tiles}\label{pppath}

The labels of $\S$\ref{ppcartansec} are attached to blocks of arbitrary size, and do not form a finite Markov process. We show that they can be replaced by a stationary path on a finite graph with vertex set $J$, having one edge for each positive long tile of the tiling.

For an object $W$ of even parity write
\[
      N_W(v,w)=\dim\Hom(V_w,V_vW),\qquad v,w\in J,
\]
and write $N_a=N_{V_a}$. These matrices multiply under tensor product. For $a,v,w\in J$ we fix a set with $N_a(v,w)$ elements, which we call the \emph{legs of type $a$ from $v$ to $w$}. In particular there is one leg of type $0$ from $v$ to itself and none from $v$ to $w\ne v$, and there is one leg of type $a$ from $0$ to $a$ and none from $0$ to $w\ne a$. The fusion ring is commutative, since the fusion rule with $X$ expresses every simple as a polynomial in $X$. The object $Y=V_2X$ contains $X$, including when $k=2$. Hence $Z=Y^2$ contains $X^2=\one\oplus V_2$. The graph for tensoring by $X^2$ on the even vertices has loops and joins successive even vertices. Thus $N_Z$ is primitive. It is symmetric by self-duality, and its positive eigenvector $d=(d_v)_{v\in J}$ has eigenvalue $\Delta$.

Place one slot at the start of each positive long tile. Given the tiling, put a stationary path of $N_Z$ on the slots in increasing order, with vertex law and individual edge probabilities
\begin{equation}\label{ppedge}
     \pi_v=\frac{d_v^2}{\sum_{w\in J}d_w^2},\qquad
     p(e)=\frac{d_w}{\Delta d_v}\quad(e:v\to w).
\end{equation}
Parallel edges are distinguished. Stationarity makes the choice of an origin for indexing the slots immaterial. On the space of tilings with such a path, which we call the path space, let $\Tt_{\rm path}$ be the relation of balanced finite changes. Thus two points are equivalent if their tilings are related by a balanced change and if, outside a finite interval, their paths have the same edges at the same physical positions. The number of slots inside the interval may be different.

\begin{theorem}\label{ppcoding}
There is a translation-equivariant measure-space isomorphism from the path space with $\Tt_{\rm path}$ to $\widehat\Omega$ with $\widehat{\Tt}$, keeping the tiling fixed and identifying the two relations on conull sets.
\end{theorem}

\begin{proof}
The idea is the following. By a computation in the fusion ring, the paths across a block $B$ from a vertex $v$ to a vertex $w$ are as many as the pairs formed by a complete labeling of $B$, of some type $c$, and a leg of type $c$ from $v$ to $w$. By choosing such bijections inductively one associates to each path a labeling of all the blocks. To recover the path from the labeling, we choose the bijections so that there is a channel which, whenever it occurs at a block, determines the path on the child of this block. Almost surely this channel occurs at arbitrarily large blocks.

\partproof{The upward map}
At a block with child types $a_1,\ldots,a_s$ and endpoint packages $P,Q$, put $r=o(P)$, $t=o(Q)$. The left package begins with a positive sign, the right with a negative sign, and both have an odd number of long tiles. Hence $m(P)=2r-1$, $m(Q)=2t+1$. The identity
\begin{equation}\label{ppfusion}
 N_Z^r N_{a_1}\cdots N_{a_s} N_Z^t
         =\sum_{c\in J} \dim\Hom(V_c,W_B)\, N_c
\end{equation}
follows by taking classes in the fusion ring in \eqref{ppnode}. Indeed the product of the two endpoint classes is $[Y]^{2(r+t)}$. The calculation takes place first in the full ring and then on the even vertices. For a single zero package $P$ the left side is simply $N_Z^{o(P)}$.

For fixed exterior vertices $v,w$, choose a bijection between the objects counted by the two $(v,w)$ entries of \eqref{ppfusion}. On the left these are $r$ path edges, one leg for each child, and $t$ path edges, including all intermediate vertices. On the right they are a channel of type $c$ and a leg of type $c$ from $v$ to $w$. Use the same bijection whenever the endpoint counts, ordered child types and exterior vertices agree. Part of these bijections will be prescribed below. They are bijections between finite sets of labels only. The isometries chosen in $\S$\ref{ppcartansec}, and hence \eqref{ppmatrix} and Proposition~\ref{ppcartan}, are not affected by their choice.

Apply the bijections from the leaves upwards, recording each channel and passing its leg to the parent. Given a complete labeling $F$ of type $c$ on $B$ and exterior vertices $v,w$, the only remaining choice in this construction on $B$ is a leg of type $c$ from $v$ to $w$. Conversely each such choice recovers a unique path on $B$ by descent. Thus the probability of $F$ given entrance $v$ is
\[
           \sum_w N_c(v,w)\frac{d_w}{\Delta^{o(B)}d_v}
                        =\frac{d_c}{\Delta^{o(B)}} .
\]
This does not depend on $v$ and agrees with \eqref{ppweight}. Since every finite set of nodes is contained in a single larger block, the map so obtained carries the law of the tiling and the path onto $\widehat\mu$. It keeps the tiling fixed and commutes with translation.

\partproof{A channel that determines the path on a child}
We now consider in \eqref{ppfusion} the special case where the block has just one child, of type $a$, and the two endpoint packages have $M=2\lfloor k/2\rfloor+1$ long tiles each. Since $m(P)=2r-1$ and $m(Q)=2t+1$, this means that
\[
    t=\lfloor k/2\rfloor,\qquad r=t+1 .
\]
Then both $N_Z^r$ and $N_Z^t$ have strictly positive entries, since the graph of $N_Z$ has a loop at every vertex and joins successive elements of $J$, and any two elements of $J$ are joined by at most $t$ steps. Thus for every $v\in J$ we can join $v$ to itself along a path of the following form, whose middle leg is unique.
\begin{equation}\label{ppreset}
 v \ \xrightarrow{\ r\ \text{edges of } Z\ }\ 0
   \ \xrightarrow{\ \text{leg of type }a\ }\ a
   \ \xrightarrow{\ t\ \text{edges of } Z\ }\ v .
\end{equation}
For $v=0$ this shows that the $(0,0)$ entry of the left side of \eqref{ppfusion} is not zero. Since $N_c(0,0)=0$ for $c\ne0$, there exists a channel of type $0$. Fix one such channel $j_a$. For each $v$ we require that the bijection for the exterior vertices $v,v$ associate to one fixed path of the form \eqref{ppreset} the channel $j_a$ and the unique leg of type $0$ from $v$ to $v$. This prescribes just one value of each bijection, and the bijections can be completed arbitrarily.

Whenever the channel $j_a$ occurs at such a block, the exterior vertices of the block are equal, since a leg of type $0$ joins a vertex only to itself. Whatever their common value, the path enters the child at $0$ and leaves it at $a$, and the leg of the child is the unique one from $0$ to $a$. By descending inside the child one recovers from the labels the entire path on it, so that a single occurrence suffices. We call such an occurrence of $j_a$ \emph{successful}, and the only child of the block its \emph{central child}. At index $2$ the matrix $N_Z$ is the two by two matrix of ones and the same prescription applies.

\partproof{Almost sure inversion}
Under the labeling law, condition on a package boundary at zero and expose the packages and labels in the successive blocks $[a_j,b_j)$ of \eqref{pparcs}. The two exterior tails still have their independent product laws. Indeed $\{a_j=-l,b_j=l'\}$ is determined by packages $-l,\ldots,l'-1$, and the labels use only the independent variables inside the block. Thus with conditional probability $\big[\lambda^3(1-\lambda)^M\big]^2$ the two adjacent exterior packages are respectively
\[
                     U\ltile^{M-3},\qquad V\ltile^{M-3}.
\]
These are complete packages, since $M\ge3$ and they contain no further marker. Their increments are $+1,-1$, so the next block consists of these packages and the single child $[a_j,b_j)$. Given the child's type $a$, the fresh choice at the parent gives $j_a$ with probability $1/(\Delta^M d_a)$. Hence the conditional probability of success at each step is bounded below by a fixed positive constant. Success is known at the next step, so iteration gives infinitely many successes almost surely.

This holds at every package boundary by translation and countability. Thus almost surely every slot is contained in the central child of a successful occurrence, and the edge of the path at this slot is determined by the labels inside this block. Different occurrences of this kind give the same edge, since the vertices at the ends of the central child and its leg do not depend on what happens outside the block. Using for each slot the smallest such block we obtain a measurable map, commuting with translation, which recovers almost every path from its labeling. Since the upward map carries the law of the path space onto $\widehat\mu$, the two maps are inverse to each other on conull sets.

\partproof{Finite changes}
Given a finite change in $\Tt_{\rm path}$, choose in the first labeling a successful occurrence of a channel $j_a$ whose central child contains the entire change in its interior. We can take this child large enough to be a common enclosing block by balance. Its entrance and exit vertices agree in both paths because the neighboring exterior edges agree. The entrance is $0$ by \eqref{ppreset} in the first path, hence in both. Since there is a leg of type $c$ from $0$ to $w$ only for $c=w$, and then only one, the exit vertex determines the type and the leg of the child. Thus the upward constructions agree at all strict ancestors, and the two labelings are equivalent under $\widehat{\Tt}$.

Conversely, suppose a change of labeling and base lies in $\widehat{\Tt}$, witnessed by a common block with the same root type. Take a successful occurrence so high that its central child strictly contains this block. This occurrence is the same on both sides. Starting with the known leg of the central child, descend to the changed block. At each step the two inverse bijections have the same input and use the same child types. They give identical endpoint paths and identical data on all siblings. Thus all path edges in this central child outside the changed block agree. Taking arbitrarily large successful occurrences gives equality on the whole exterior. Both inclusions hold on invariant conull sets, since the countably many finite changes are nonsingular, as also follows directly for paths from \eqref{ppedge} and \eqref{ppratio}.
\end{proof}

\section{The Markov shift for index less than four}\label{ppfinish}

We show that the tiling and the path of $\S$\ref{pppath} form together a finite Markov shift, and conclude the proof of Theorem~\ref{ppmain} for $\alpha<4$. By a Markov law on a finite graph, in which parallel edges are distinguished, we mean here the stationary law of the two-sided paths of the graph for which each edge is chosen with a fixed positive probability at its initial vertex. We give to a finite path the product of the probabilities of its successive edges. By the equal-product relation of the Markov law we mean the relation given by the finite replacements of paths between common endpoints which preserve this product.

\begin{proposition}\label{ppmarkov}
There exist a finite primitive graph and a Markov law of entropy $\ln\delta$ on it, such that the path space of $\S$\ref{pppath} is isomorphic to the space of paths of the graph by a measure-preserving isomorphism which commutes with translation and carries $\Tt_{\rm path}$ onto the equal-product relation.
\end{proposition}
\begin{proof}
We describe the Markov chain, the time being the physical site. A state consists of a list of six tiles, namely the tile containing the site and the next five, the position of the site in its tile, a sign and a vertex $v\in J$. The sign is $+$ if the list is the marker $U$ and $-$ if it is the marker $V$. Otherwise it is the sign carried by the preceding tile if that tile is short, and the opposite one if that tile is long. Thus the sign attached to a long tile is the one given to it in $\S$\ref{ppbalance}. The transitions are the following. At the first site of a long tile with sign $+$ the vertex moves along an edge $e$ of $N_Z$ chosen with the probability $p(e)$ of \eqref{ppedge}. At all the other sites it does not change. At the last site of each tile the first tile of the list is removed, and a new tile is added at the end of the list, equal to $\st$ with probability $\lambda$ and to $\ltile$ with probability $1-\lambda$. The edges of the graph are the possible transitions, the choices of $e$ and of the new tile being recorded on them.

A point of the path space determines the successive states and transitions, the sign being found from the last preceding marker and the vertex from the last preceding slot. Conversely the tiling and the path are read from the transitions. We check that under this identification the stationary law of the path space becomes a Markov law. At the end of the $i$th tile the tile added to the list is the $(i+6)$th. The preceding states and transitions involve only the tiles up to the $(i+5)$th and the edges of the path at the preceding slots. Hence, conditionally on them, the new tile has the probabilities $\lambda,1-\lambda$, and at a slot the new edge has the probabilities \eqref{ppedge}. Finally, a finite change in the path space changes only finitely many transitions, since the sign is determined anew at the next common marker, and the converse is clear.

The shift on the tiling is mixing, since the Markov chain on $0,1,2$ in the proof of Corollary~\ref{ppabelian} is irreducible and aperiodic. Given the tiling, correlations between path events in two separated windows tend to zero, since the number of intervening slots tends to infinity and the transition matrix in \eqref{ppedge} is primitive. The conditional law of the path in a window depends only on the slots in that window, so that the conditional marginal probabilities are translates of functions of the mixing base. Integrating proves mixing for cylinders of the full process. Thus its graph on the stationary support is primitive.

Consider a word of complete tiles of physical length $L$, with $m$ long tiles, $o$ of them positive, and put $h=2o-m$. Let $u_0,u_1$ be the lists of six tiles at its beginning and at its end, and $v_0,v_1$ the corresponding vertices. The product of the probabilities of its transitions is
\begin{equation}\label{pplikelihood}
      \frac{w(u_1)}{w(u_0)}\,\frac{d_{v_1}}{d_{v_0}}\,
         \delta^{-L} D_Y^m\Delta^{-o}
      =\frac{w(u_1)}{w(u_0)}\,\frac{d_{v_1}}{d_{v_0}}\,
         \delta^{-L}D_Y^{-h}.
\end{equation}
Indeed, if the word consists of the tiles $1,\ldots,l$, the tiles added to the list are $7,\ldots,l+6$. The product of their weights is that of the tiles $1,\ldots,l$, which is $\delta^{-L}D_Y^m$ by \eqref{ppelementweight}, multiplied by $w(u_1)/w(u_0)$. The product of the edge probabilities \eqref{ppedge} is $\Delta^{-o}d_{v_1}/d_{v_0}$. Consider now a finite change, and take two common package boundaries enclosing it at which the states are the same in both configurations. The two words between them have the same $L,u_0,u_1,v_0,v_1$. Since $D_Y>1$, their products \eqref{pplikelihood} are equal if and only if the values of $h$ are equal, i.e., if and only if the change is balanced.

This also computes the entropy. The mean signed count per site is $\E h(P)/\E |P|=0$ under the package law, by the symmetry exchanging $U,V$. Thus the expected sum of the signs of the long tiles beginning in any $L$ given sites is zero. Omitting the partial tiles at the ends changes this sum and the logarithm of the product of the transition probabilities by bounded amounts. The two endpoint ratios in \eqref{pplikelihood} are bounded above and away from zero. The expected value of this logarithm is therefore $-L\ln\delta+O(1)$, so that the entropy is $\ln\delta$.
\end{proof}

\begin{proof}[Proof of Theorem~\ref{ppmain} for $\alpha<4$]
Take $A$ from Proposition~\ref{ppcartan}. Theorem~\ref{ppcoding} and Proposition~\ref{ppmarkov} identify its measured relation and translation with those of the indicated finite Markov shift. The entropy $\ln\delta$ being positive, by \cite[Thm.~7.1]{NP} this system is isomorphic to the Bernoulli system with its equal-product relation for every finite $p$ with $H(p)=\ln\delta$. The induced isomorphism of untwisted relation algebras takes each partial graph to its image, preserving the diagonal and intertwining the canonical lifts. This proves the theorem for $\alpha<4$.
\end{proof}

\section{The case of index four}\label{four}

Suppose now that $\lambda=1/4$. We return to the description in $\S$\ref{ppcoeff}, with all finite replacements of the tiling allowed. Thus
\[
 D_Y=6,\qquad Y=V_2X=V_1\oplus V_3,\qquad d_a=a+1\quad (a\ge0).
\]
The matrix units of $\S$\ref{ppcartansec} can again be chosen on
successive intervals. The difficulty is in identifying the resulting
relation. Indeed the weights $d_a^2$ in \eqref{ppedge} are no longer
summable. We give a direct identification using the fact that the
$d_a$ are now ordinary dimensions.

Give each long tile, independently, one of six colors of equal
probabilities. Denote the resulting space by $(\Omega_6,\mu_6)$ and
by $\Tt_6$ the relation of all finite changes of the colored tiling, with
common physical boundaries at both ends as in $\S$\ref{ppcoeff}.
A prescribed word of physical length $l$, including its colors, has
conditional probability $2^{-l}$ at a boundary, since
\[
                 \mu(\st\mid\text{boundary})=2^{-2},\qquad
                 \mu(\ltile\mid\text{boundary})/6=2^{-3}.
\]
In particular $\Tt_6$ preserves $\mu_6$.

\begin{theorem}\label{fouriso}
For $\lambda=1/4$ there is a trace-preserving isomorphism of $R$ onto $L(\Tt_6)$ which takes $D$ onto the functions of the uncolored tiling and $\rho_\lambda$ onto the canonical lift of translation.
\end{theorem}

The proof will be given in several steps. We first deduce Theorem~\ref{ppmain} for $\alpha=4$ from it. Number the colors from $1$ to $6$ and make the following substitutions, with one bit at each physical site,
\[
 \begin{array}{c|ccccccc}
  \text{colored tile}&\st&\ltile_1&\ltile_2&\ltile_3&\ltile_4&\ltile_5&\ltile_6\\ \hline
  \text{bits}&01&000&001&100&101&110&111
 \end{array}
\]
We show that this gives an isomorphism of $(\Omega_6,\mu_6)$, with translation and with the relation $\Tt_6$, onto the fair binary shift with its relation of all finite changes. By Theorem~\ref{fouriso} this implies Theorem~\ref{ppmain} for $\alpha=4$.

To decode, take two bits at a boundary if they are $01$, and three otherwise. Every occurrence of $0101$ forces a boundary immediately after it. Indeed the first boundary at or after its start is at offset $0$, $1$ or $2$, and the rule reaches offset $4$ in all three cases. This word occurs arbitrarily far in both directions almost surely. Decoding from any of these forced boundaries gives the same future, since it passes through all the later ones. Thus almost every sequence of bits comes from exactly one colored tiling.

Whether a site is a boundary depends only on the preceding bits, since from a previous forced boundary one need only test whether a concatenation of complete words ends there. Conditional on a boundary, the successive words on its right therefore have the prescribed product law. Translating to the leftmost boundary of a finite list gives the two-sided law, with boundary frequency the reciprocal mean length. This identifies the inverse of concatenation. A finite change of bits affects only the decoding between two common occurrences of $0101$ enclosing it, and a finite substitution of complete words of the same physical length changes only finitely many bits.

\partproof{Intervals and matrix units}
Let $r_1<r_2<\cdots$ be positive integers, to be chosen inductively.
Make a cut of order $n$ at the beginning of each maximal run of at
least $r_n$ consecutive long tiles. The intervals between successive
cuts, closed on the left and open on the right, are the blocks of
order $n$. The blocks of order $n-1$ in such a block are its children.
We distinguish blocks of different orders even when their endpoints
coincide. Almost surely there are cuts of each order on both sides and
the cuts eventually leave every finite interval. In particular every
finite set lies in a common block at all sufficiently high orders.

For a finite substitution take a common short tile strictly on either
side of the substituted words. Only the runs between these two tiles
can have changed. Thus, at all sufficiently high orders, all cuts
coincide and a single block contains the two short tiles and all
intervening tiles. In the next larger block the children correspond
in order and position and only this one child can have changed. The
same observation applies to any finite family of related tilings.

Write $m(B)$ for the number of long tiles in $B$. As in
$\S$\ref{ppcartansec} choose, in spatial order, a decomposition into
simple summands of
\begin{equation}\label{fourW}
 W_B=\begin{cases}
     Y^{m(B)}, & B\text{ of order one},\\
     V_{a_1}\cdots V_{a_s}, & B\text{ with children of types }
                                      a_1,\ldots,a_s .
     \end{cases}
\end{equation}
Use the same isometries for the same ordered data. A channel is a
copy $j$ of $V_c$ in this decomposition. Given the tiling, choose
channels from below upwards with probabilities $d_c/\dim W_B$ for
each such copy, using independent random variables on the blocks.
The label records $(c,j)$. A complete labeling $F$ of $B$, including
all its descendants, with root type $c$, has probability
\begin{equation}\label{fourweight}
             \Prob(F\mid\text{tiling})=d_c\,6^{-m(B)} .
\end{equation}
Indeed the intermediate dimensions cancel. The isometries
$i_F:V_c\to Y^{m(B)}$ form a resolution of the identity.

On the labeled space let $\mathcal S$ consist of the finite changes
of the base and labels. Thus the tilings differ by a finite substitution
and all but finitely many blocks are common to both, with the same
labels. Equivalently there is a common enclosing block
$B$ as above, with equal root types, identical labels off $B$ and
identical channels at every strict ancestor of $B$. Indeed $B$ has
only finitely many descendants. Conversely, at a sufficiently high order
the common enclosing block contains all the blocks with changed labels,
and its own label and those of its ancestors are unchanged.

\begin{lemma}\label{fourgraph}
For every choice of $r_1<r_2<\cdots$ the labeled measure is invariant
under $\mathcal S$, and there is a trace-preserving isomorphism
$R\simeq L(\mathcal S)$ which takes $\rho_\lambda$ onto the canonical lift
of translation and $D$ onto the functions of the uncolored tiling.
\end{lemma}
\begin{proof}
Apply the proof of Proposition~\ref{ppcartan}, replacing now a block $B$ by a block $B'$ of the same order, with the same endpoints and the same exterior. The base ratio $6^{m(B')-m(B)}$ cancels the ratio in \eqref{fourweight} for equal root types. As $F,F'$ range over the complete labelings of $B,B'$ with equal root types, $i_{F'}i_F^*$ form a basis of $\Hom(Y^{m(B)},Y^{m(B')})$. At the parent the ordered child types agree, so the same resolution gives \eqref{ppmatrix}, with only the siblings as exterior factors, and with none if $B$ is the only child. These two identities and the existence of common enclosing blocks, to which the interval of any operator \eqref{ppelement} can be enlarged, are exactly what the proof uses for the trace and the equivariant isomorphism.
\end{proof}

\partproof{A consequence of factoriality}
For a nonzero finite dimensional representation $U$ of $SU(2)$ put
\[
 m_c(U)=\dim\Hom(V_c,U),\qquad K_U(c)=\frac{d_c\,m_c(U)}{\dim U}.
\]
Thus $K_U$ gives the normalized traces of the minimal central projections of
$\End_{SU(2)}(U)$, indexed by type and extended by zero.

\begin{lemma}\label{smooth}
If $a\equiv a'\pmod 2$, then
\[
     \lim_{q\to\infty}\ \sup_T
       \|K_{TV_aX^q}-K_{TV_{a'}X^q}\|_1=0 ,
\]
where $T$ ranges over all nonzero finite dimensional representations.
\end{lemma}
\begin{proof}
Put $A_j=\End_{SU(2)}(X^j)=\alg_{0,j}$, with the inclusions at the
right end. By $\S$\ref{ppcoeff} these are the finite dimensional
algebras of the Jones projections, and
$R_+=(\bigcup_j A_j)''$ is the unilateral factor. Thus
$A_j'\cap R_+\downarrow\C1$. For $x\in A_k$, $j\ge k$, we have
\[
 E_{Z(A_j)}(x)=E_{A_j'\cap R_+}(x)
                   \ \longrightarrow\ \tau(x)1\quad\text{in }L^2 .
\]
Indeed averaging over $\U(A_j)$ gives the equality. The orthogonal
projections onto the decreasing spaces $L^2(A_j'\cap R_+)$ converge
strongly to the projection onto their intersection. A vector of the
intersection commutes with all the $A_j$, hence with $R_+$, and is a
scalar since $R_+$ is a factor.

By parity choose $k$ such that $V_a,V_{a'}$ both occur in $X^k$.
Let $p,p'\in A_k$ be minimal projections onto one copy of each.
For the central projection $z_c$ of type $c$ in $A_{k+q}$,
\[
      \frac{\tau(pz_c)}{\tau(p)}=K_{V_aX^q}(c),
\]
since $p$ at this level projects onto $V_aX^q$. Consequently
\[
 \|K_{V_aX^q}-K_{V_{a'}X^q}\|_1
    =\left\|E_{Z(A_{k+q})}
       \left(\frac{p}{\tau(p)}-\frac{p'}{\tau(p')}\right)\right\|_1
    \longrightarrow0 .
\]
Finally $K_{TU}=\sum_c K_U(c)K_{TV_c}$, by adding the multiplicities in $TV_c$ over the copies of $V_c$ in $U$. Tensoring with the same $T$
therefore contracts the $\ell^1$ distance.
\end{proof}

\partproof{Choice of the finite bijections}
Write $[d]=\{1,\ldots,d\}$, $[0]=\varnothing$. The color words on a block
$B$ are $6^{m(B)}=\dim Y^{m(B)}$ in number, as many as the pairs
$(F,v)$ with $F$ a complete labeling of $B$, $c$ its root type and
$v\in[d_c]$. We shall choose bijections between these two sets by
induction on the order, so that the finite changes of colors correspond
to the finite changes of labels. Thus a copy of $V_a$ will carry, in addition to
its label, an index in $[d_a]$ to be passed to the parent. In
particular a child of type $1$ carries one binary index. We shall
use a number $q$ of these children, always the first $q$ of type $1$
from the left. Their indices taken together give $u\in[N]$, $N=2^q$.
The other indices form a tuple $\xi$. The following choice has two
purposes. The label at the parent will usually determine $\xi$.
Also, when one of the other children changes, the same $u$ will
usually give the same type and index at the parent.

More precisely, let $\mathbf a=(a_1,\ldots,a_s)$ be the full ordered
list of child types, with at least $q$ entries equal to $1$. Let
$I_{\mathbf a}$ be the positions of the first $q$ such entries and put
\[
 W_{\mathbf a}=V_{a_1}\cdots V_{a_s},\quad
 \Xi_{\mathbf a}=\prod_{i\notin I_{\mathbf a}}[d_{a_i}],\quad
 D_{\mathbf a}=|\Xi_{\mathbf a}|,\quad m_c=m_c(W_{\mathbf a}).
\]
The empty product has one member. We need bijections
\begin{equation}\label{newbij}
       \Xi_{\mathbf a}\times[N]\longrightarrow
       \coprod_{c\ge0}\big(\{c\}\times[m_c]\times[d_c]\big),\qquad
                 (\xi,u)\longmapsto(c,j,v).
\end{equation}
Both sides have $D_{\mathbf a}N$ members. Here $(c,j)$ is the label
recorded at the parent and $v$ the index passed on. Grouping the
indices in this way leaves the order in \eqref{fourW} unchanged.

\begin{lemma}\label{match}
For every sufficiently large $q$ one can choose \eqref{newbij}
simultaneously for all the indicated lists with
$s,\sum_i a_i\le(q+1)^2$, so that the following hold.
\begin{enumerate}
\item For each list there is a set of channels $(c,j)$, called
distinguished, such that if $(\xi,u)\mapsto(c,j,v)$ with $(c,j)$
distinguished, then $\xi$ is determined by $(c,j)$. For every fixed $\xi$
and for $u$ uniformly distributed in $[N]$, the probability that $(c,j)$ is
not distinguished is at most $1/q$.
\item Let $\mathbf a,\mathbf a'$ be two such lists and let
$\xi\in\Xi_{\mathbf a}$, $\xi'\in\Xi_{\mathbf a'}$ be arbitrary. If
$(\xi,u)\mapsto(c,j,v)$ and $(\xi',u)\mapsto(c',j',v')$ under the two
bijections, with the same $u$ uniformly distributed in $[N]$, then
\begin{equation}\label{probmatch}
 \Prob\{(c,v)\ne(c',v')\}\le
       \|K_{W_{\mathbf a}}-K_{W_{\mathbf a'}}\|_1+5/q .
\end{equation}
\end{enumerate}
\end{lemma}
\begin{proof}
Put $b=(q+1)^2$, $\epsilon=1/q$. There are at most $L=(b+1)^{b+1}$ lists and $P=(b+1)(b+2)/2$ possible pairs $z=(c,v)$, since $c\le\sum_i a_i$. For uniform input the pair must have law
\[
       p_{\mathbf a}(c,v)=\frac{m_c}{D_{\mathbf a}N}.
\]
Its last index is uniform given $c$, so the $\ell^1$ distance between two such laws equals the distance between their type distributions.

We first assign a pair to each $u$, simultaneously for all lists. Take a common denominator $\kappa$ of the values of these laws and associate to each law $p$ the set $E_p=\{(z,i):1\le i\le\kappa p(z)\}$. For each $u\in[N]$ order the union of these sets uniformly at random, independently for different $u$. Use the first element of $E_p$ in this order and denote its first coordinate by $G_p(u)$. This has law $p$. Two choices agree whenever the first element of $E_p\cup E_{p'}$ lies in the intersection. Thus
\[
       \Prob\{G_p(u)\ne G_{p'}(u)\}
       \le |E_p\mathbin{\triangle}E_{p'}|/|E_p\cup E_{p'}|
       \le\|p-p'\|_1 .
\]

We claim that for large $q$ the orders can be fixed so that the following holds. For each list $\mathbf a$ and each set $E$ of pairs, the proportion of the $u\in[N]$ with $G_{p_{\mathbf a}}(u)\in E$ differs from $p_{\mathbf a}(E)$ by at most $\epsilon$. For any two lists, the proportion of the $u$ at which the two choices differ exceeds the probability of this event by at most $\epsilon$. Indeed the orders for different $u$ are independent, so that by Hoeffding's inequality each condition fails with probability at most $2\exp(-2N\epsilon^2)$. The probability that one of them fails is thus at most $2(L2^P+L^2)\exp(-2N\epsilon^2)=o(1)$, since $P,\ln L$ grow at most polynomially and $N=2^q$.

For a fixed list let $p=p_{\mathbf a}$, $h_z=|G_p^{-1}(z)|$ and
$k_c=\lfloor Np(c,v)\rfloor=\lfloor m_c/D_{\mathbf a}\rfloor$.
For each $z=(c,v)$ retain $\min(h_z,k_c)$ elements of its fiber, then fill the deficits from the surplus to obtain disjoint sets $S_{c,v}$ of size $k_c$. This is possible since $\sum_c d_ck_c\le N$. Each $u$ is thus retained, moved or left unused. Since $k_c>Np(z)-1$, the fraction of those moved or left unused is
\[
       \frac1N\sum_{z=(c,v)}(h_z-k_c)_+
       \le\max_E\bigg(\sum_{z\in E}h_z/N-p(E)\bigg)+P/N
       \le 2\epsilon ,
\]
by taking $E$ to be the set of positive excesses over $Np(z)$ and using $P/N\le\epsilon$ for large $q$. The unused fraction alone is at most $P/N$.

For each $c$ assign to the different $\xi$ disjoint sets of $k_c$ distinguished channels, possible since $D_{\mathbf a}k_c\le m_c$. For each $v$ use $S_{c,v}$ to enumerate the same channels for this $\xi$, with last index $v$. This uses each distinguished output once. The remaining inputs are those with $u$ unused, the remaining outputs those with undistinguished channels, and they are equal in number. Complete the bijection arbitrarily between them. This proves $1^\circ$, as $P/N\le\epsilon$. For every retained $u$ we have $(c,v)=G_p(u)$, whatever the value of $\xi$. Hence the original disagreement bound increases by at most $\epsilon$ for sampling and $2\epsilon$ on each side for the adjustments, proving $2^\circ$.
\end{proof}

\partproof{Choice of the orders}
For a block $B$ put $q(B)=\lfloor\sqrt{|B|}\rfloor$, with $|B|$
its physical length. For each $n\ge2$ and integer $t\ge1$, choose
$Q_n(t)\ge 2^n$ sufficiently large for Lemma~\ref{match} and so that
for all $q\ge Q_n(t)$
\begin{equation}\label{sizes}
 \sup_T\|K_{TV_aX^q}-K_{TV_{a'}X^q}\|_1\le 2^{-n}
       \quad(0\le a,a'\le t,\ a\equiv a'\!\!\pmod2).
\end{equation}
This is possible by Lemma~\ref{smooth}, since the set of pairs is
finite.

Denote by $B_n(x)$ the block of order $n$ containing the site $x$.
We choose the $r_n$ so that, almost surely, for each $x$ and all
sufficiently large $n$, writing $B=B_n(x)$ and $C=B_{n-1}(x)$, we have
\begin{equation}\label{enough}
 \begin{gathered}
 q(B)\ge Q_n(|C|),\\
 \text{at least }q(B)\text{ children of }B\text{ of type }1
                              \text{ lie strictly to the left of }C .
 \end{gathered}
\end{equation}
This choice is made under the labeled law \eqref{fourweight}, before
making any identification with the colored tiling.

Start with $r_1=1$. Having fixed $r_1,\ldots,r_{n-1}$, put $h=r_{n-1}$.
The blocks of order $n-1$ of type $1$ have positive lower density.
Indeed, each occurrence of the word
\[
                 \st\ltile^{\,2h+1}\st\ltile^{\,2h}\st
\]
gives a block of order $n-1$ consisting of the first run and the
short tile immediately following it, since both runs have at least $h$
tiles and are therefore preceded by cuts. The type of a block has the
parity of its number of long tiles, whence the odd exponent.
The object $Y^{2h+1}$ contains $X$, since $Y$ contains $X$ and $X^2$
contains $\one$. By \eqref{fourweight} the block thus has type $1$
with probability at least $2/6^{2h+1}$. More explicitly, condition at
a tile boundary and test disjoint strings of the indicated length on
the left. The tile trials are independent, by stationarity, and, given the tiling, the
labelings on the blocks so obtained are independent. The strong law
and the bounded tile lengths give a strictly positive lower density
in physical sites. This holds at every site by translation.

Now let $r_n$ tend to infinity and write $l=|B_n(0)|$. The blocks of
order $n-1$ and their types do not depend on $r_n$. Since $l\ge3r_n$,
the first requirement in \eqref{enough} thus holds with probability
tending to one.
By stationarity, conditional on $l$, the position of zero in this
block is uniform. Indeed the $l$ events that a block of length $l$ starts at $-j$,
$0\le j<l$, are translates. The probability that fewer than
$\lfloor l^{3/4}\rfloor$ sites in the block precede zero is therefore
at most $(3r_n)^{-1/4}$. By the positive lower
density there is an almost surely finite $l_0$, determined by the blocks
of order $n-1$ and their types, such that for all $l\ge l_0$ the interval
$[-\lfloor l^{3/4}\rfloor,0)$ contains at least $\lfloor\sqrt l\rfloor$
whole blocks of order $n-1$ of type $1$. If this interval lies in
$B_n(0)$, they are children of $B_n(0)$ preceding the one which contains
zero. Since $l_0$ does not depend on $r_n$, the probability that
$l<l_0$ is at most that of $3r_n<l_0$, and tends to zero.
This proves the second requirement in probability.
Choose $r_n>r_{n-1}$ so that the probability of failure of
\eqref{enough} at zero is at most $2^{-n}$. Later choices leave this
law unchanged. Summability and translation give \eqref{enough}.

\begin{proof}[Conclusion of the proof of Theorem~\ref{fouriso}]
\textit{The map and its inverse.} ---\enspace
In each block of order one use any fixed bijection between the
$6^{m(B)}$ color words and the triples $(c,j,v)$, where $(c,j)$ is a
channel in $Y^{m(B)}$ and $v\in[d_c]$. Record $(c,j)$ and pass $v$
to the parent. Thus all colors enter at order one.

At each higher block $B$ apply \eqref{newbij} to the indices received
from the children, using $q=q(B)$. The selected children are the first
$q$ of type $1$ and their indices give $u$ in their order. The remaining
indices give $\xi$. The size restrictions of Lemma~\ref{match} hold
since $s\le|B|$ and $\sum a_i\le 3m(B)\le |B|<(q+1)^2$. If $q$ is too
small for the lemma or there are fewer than $q$ children of type $1$,
use any bijection from the full product of the child index sets onto
the triples, with no distinguished channels. At order one the
bijection depends only on $m(B)$. At higher orders, including the
exceptional cases, it depends only on $q$ and the ordered list of
child types. In particular all choices commute with translation.

Induction on the order shows that for a fixed tiling the colors in
$B$ correspond bijectively to a complete labeling $F$ and an index
$v\in[d_c]$, $c$ the root type of $F$. This proves \eqref{fourweight}
and hence the required joint law, since any finite set of blocks is
contained in a common larger block. In particular, conditionally on
the tiling and the complete labelings of the children, their indices
are independent and uniform in the respective sets $[d_{a_i}]$.
Selecting children by their types leaves the selected indices
independent fair bits, even after the remaining indices are given.

At each fixed order $n$ the event \eqref{enough} is determined by the
tiling and the child labels. On this event the conditional probability
of an undistinguished channel at $B_n(x)$ is at most $1/q(B_n(x))\le
2^{-n}$. Thus almost surely, at all sufficiently high orders above
each $x$, the channel is distinguished and the child containing $x$
is unselected. Its index is therefore determined by the parent label
and the ordered child types. This index and the complete labeling of
that child recover all its colors by ordinary inverse bijections.
Taking the first such order for each long tile gives a measurable,
translation-equivariant inverse almost everywhere.

\partproof{Finite changes of colors}
Fix a substitution of colored words of the same physical length $l$ at a boundary $x$. It preserves measure on its domain since each such word has weight $2^{-l}$. For almost every input, at all sufficiently high orders $n$ the two tilings have common blocks $B=B_n(x)$, $C=B_{n-1}(x)$, with $C$ containing the substitution and a common short tile on either side of it. Only this child of $B$ can have changed, while its siblings keep their colors and hence their labels and indices. Moreover \eqref{enough} holds on both sides, so the same $q=q(B)$ children strictly to the left of $C$ are selected.

For the estimate fix $n$ and consider the event that these conditions hold at the order $n$, with no requirement at the other orders. The tiling determines the block condition. Reveal the colors in $C$ and the complete labelings of its siblings. Both lists of types are now known, so we can test \eqref{enough}. When it holds, reveal also the indices of the unselected siblings. This fixes $\xi,\xi'$ while leaving the common $u$ uniform on $[2^q]$, since the selected children are disjoint from the substitution and their labelings leave their indices independent and uniform.

The types $a,a'$ of $C$ are at most $|C|$ and each is congruent modulo two to the corresponding long count and hence to their common physical length. In computing multiplicities we can thus write the two products at $B$ as $TV_aX^q,TV_{a'}X^q$ with the same $T$. By \eqref{sizes} and
\eqref{probmatch} the conditional probability of different pairs $(c,v)$ is at most $2^{-n}+5\cdot2^{-n}$. Integration gives the same bound for the event that the conditions hold at order $n$ and the pairs differ.

By summability, almost surely the pairs agree at every sufficiently high common block. There the channels $j$ may still differ, but only $c,v$ pass to the parent. All strict ancestors therefore have identical inputs and labels. This proves membership in $\mathcal S$ for all countably many substitutions simultaneously.

\partproof{Finite changes of labels}
Conversely let $B$ witness an $\mathcal S$-change. Let a long tile outside $B$ be given. As we have seen, at all sufficiently high orders the ancestor of $B$ has a distinguished channel and its child containing $B$ is unselected. Take such an ancestor so high that this child contains the tile as well. The labels of the ancestor and the ordered child types are the same on both sides, hence so are the bijection and the index of this child.

Descend from the child to $B$. At each step the same label and index give the same indices for \emph{all} children. The siblings off the branch also have identical complete labelings, hence identical colors. This gives agreement at the specified tile, and thus everywhere outside $B$.

The two spaces may throughout be restricted to conull sets invariant
under translation and the respective relations, by removing the
saturations of the exceptional sets under the two countable families
of partial isomorphisms and the coding and its inverse. We have thus
identified $\Tt_6$ with $\mathcal S$. Lemma~\ref{fourgraph} proves the
theorem.
\end{proof}

\begin{proof}[Completion of the proof of Theorem~\ref{ppmain} at $\alpha=4$]
Let $A\subset R$ be the inverse image of the diagonal of $L(\Tt_6)$ under the isomorphism of Theorem~\ref{fouriso}. For $p=(1/2,1/2)$ all words of the same length have the same weight, so $\Rr_p$ is the relation of all finite changes of the bits. Thus the binary coding at the beginning of this section gives $(R,A,\rho_{1/4})\simeq(R_p,D_p,\theta_p)$. For any other finite $p$ with $H(p)=\ln2$ apply \cite[Thm.~1.1]{NP}.
\end{proof}

\division{II. The entropy of endomorphisms with prescribed range}

The idea that free independence can suppress the dynamical entropy goes back to St{\o}rmer, who proved that the free shift has entropy zero \cite{S1}, and to Choda, who proved that taking the reduced free product of an automorphism with a free shift leaves its entropy, in the sense of Sauvageot and Thouvenot \cite{ST}, unchanged \cite[Thm.~4.1]{Ch96}. Our approach is to create the required freeness by inner perturbations of the given endomorphism, which acts on an arbitrary type $\mathrm{II}_1$ factor with separable predual, using the second author's relative freeness theorem \cite[Thm.~4.3]{P14}, while retaining a prescribed amount of entropy on an invariant abelian subalgebra.

\section{Entropy and finite dimensional subalgebras}\label{ent}

We return to the notation of the introduction, with $R$ now denoting the unilateral factor when we consider the Jones subfactor. Let $M$ be a finite von Neumann algebra with a normal faithful trace $\tau$, $\tau(1)=1$. All subalgebras considered will be von Neumann subalgebras with the same unit unless otherwise specified. We denote by $\U(M)$ the unitary group of $M$, by $\|x\|_2$ the norm $\tau(x^*x)^{1/2}$ and by $M_f$ the reduced algebra $fMf$ for $f$ a projection in $M$. If $N\subset M$, $E_N$ denotes the $\tau$-preserving conditional expectation of $M$ onto $N$ and $e_N$ the orthogonal projection of $L^2(M,\tau)$ onto $L^2(N,\tau)$. An endomorphism will always be normal and unit preserving. If $M$ is a factor, it preserves the normalized trace.

Put $\eta(t)=-t\ln t$ for $t>0$, $\eta(0)=0$. If $P$ is finite dimensional and $\{p_i\}_i$ is a partition of the unity into minimal projections of $P$, then $H(P)=\sum_i\eta(\tau(p_i))$. We also recall that in the notation of \cite{PP},
\[
 H(M\mid N)=\sup_{(x_i)}\sum_i\{\tau(\eta(E_N(x_i)))-\tau(\eta(x_i))\},
\]
where $(x_i)$ runs over the finite partitions of the unity by positive elements of $M$.

We recall the definition of the joint entropy of finite dimensional subalgebras $P_0,\ldots,P_{n-1}$ of $M$ \cite{CS}. One has
\begin{equation}\label{csjoint}
 H(P_0,\ldots,P_{n-1})
   =\sup_{(a_{\mathbf i})}\bigg\{\sum_{\mathbf i}\eta\big(\tau(a_{\mathbf i})\big)
              -\sum_{s,k}\tau\big(\eta(E_{P_s}(a^s_k))\big)\bigg\},
       \qquad a^s_k=\sum_{i_s=k}a_{\mathbf i},
\end{equation}
where $\mathbf i=(i_0,\ldots,i_{n-1})$ and the supremum is taken over the finite families of positive elements $a_{\mathbf i}$ of $M$ with $\sum_{\mathbf i}a_{\mathbf i}=1$.

If $\Phi$ is a trace-preserving endomorphism of $M$ we put, as in \cite{CS,Ch91},
\[
 H(\Phi,P)=\lim_{n\to\infty}\frac1n H(P,\Phi(P),\ldots,\Phi^{n-1}(P)),
       \qquad H(\Phi)=\sup_P H(\Phi,P).
\]
The existence of the limit follows by subadditivity \cite[Thm.~2.5]{St}, since replacing all the $P_s$ by $\Phi(P_s)$ leaves the joint entropy unchanged. Indeed one may first apply $E_{\Phi(M)}$ to the elements of the partition in \eqref{csjoint} and then apply $\Phi^{-1}$.

We shall use also the following form of the definition of Connes, Narnhofer and Thirring \cite{CNT,St}. Let $\gamma_s:F_s\to M$, $0\le s<n$, be unital completely positive maps of finite dimensional algebras. Put $c_{\mathbf i}=\tau(a_{\mathbf i})$, $c^s_k=\tau(a^s_k)$ and, omitting terms of weight zero, put
\[
                    \nu^s_k(b)=(c^s_k)^{-1}\tau(a^s_k\gamma_s(b))\qquad (b\in F_s).
\]
Write $S$ for the entropy of a state on a finite dimensional algebra, computed with the unnormalized matrix traces on its simple summands. Then
\begin{equation}\label{multi}
 H_\tau(\gamma_0,\ldots,\gamma_{n-1})
 =\sup_{(a_{\mathbf i})}\bigg\{\sum_{\mathbf i}\eta(c_{\mathbf i})-\sum_{s,k}\eta(c^s_k)
       +\sum_s\Big(S(\tau\gamma_s)-\sum_k c^s_k S(\nu^s_k)\Big)\bigg\}.
\end{equation}
Indeed the decompositions of $\tau$ are given by the functionals
$\tau(a_{\mathbf i}\,\cdot\,)$. When the $\gamma_s$ are inclusions $P_s\subset M$,
\eqref{multi} reduces to \eqref{csjoint}, since
\[
 S(\tau|_{P_s})-\sum_k c^s_kS(\nu^s_k)
   =\sum_k\eta(c^s_k)-\sum_k\tau\big(\eta(E_{P_s}(a^s_k))\big),
\]
cf.\ \cite[Section~3]{St}.

We denote by $H(\Phi,\gamma)$ the limit of
$n^{-1}H_\tau(\gamma,\Phi\gamma,\ldots,\Phi^{n-1}\gamma)$ and by
$\cnt(\Phi)$ the supremum of these numbers. The limit exists by
subadditivity. Indeed split the indices into two consecutive groups
and use subadditivity of the Shannon entropy of the joint distribution
in \eqref{multi}. A common translate by $\Phi$ does not change the
supremum, by applying $E_{\Phi(M)}$ to the partition and pulling back
by $\Phi^{-1}$ on its range, or translating a partition in the other
direction. Since \eqref{multi} reduces to \eqref{csjoint} for inclusions, we have $H(\Phi)\le\cnt(\Phi)$.

By monotonicity of relative entropy, composition of each $\gamma_s$ on the right with a unital completely positive map can only decrease \eqref{multi}. In fact the last difference in parentheses is the sum of the relative entropies of $\nu^s_k$ with respect to $\tau\gamma_s$, with weights $c^s_k$. In particular if $\gamma_s(F_s)\subset P_s$ then \eqref{multi} is majorized by \eqref{csjoint}. If all the $P_s$ are contained in a finite dimensional algebra $P$, this last quantity is majorized by $H(P)$ \cite[Thm.~2.5]{St}.

\begin{lemma}\label{compare}
Let $\gamma_s,\delta_s:F\to M$, $0\le s<n$, be unital completely positive maps, with $F$ finite dimensional and $\tau\gamma_s=\tau\delta_s$. Let $\mathcal X$ be a basis of $F$ consisting of self-adjoint elements. If
\[
 \sup_{(a_i)}\,\frac1n\sum_{s<n}\sum_i
             |\tau(a_i(\gamma_s(b)-\delta_s(b)))|\le\epsilon
                          \qquad(b\in\mathcal X),
\]
the supremum being taken over all finite partitions of the unity in $M_+$, then
\[
 n^{-1}\big|H_\tau(\gamma_0,\ldots,\gamma_{n-1})
          -H_\tau(\delta_0,\ldots,\delta_{n-1})\big|\le c_{\mathcal X}(\epsilon),
\]
where the function $c_{\mathcal X}$ depends only on $\mathcal X$ and $\lim_{\epsilon\to0}c_{\mathcal X}(\epsilon)=0$.
\end{lemma}
\begin{proof}
Fix $(a_{\mathbf i})$ in \eqref{multi}. Denote by $\widetilde\nu^s_k$ the states corresponding to $\delta_s$. The numbers $c_{\mathbf i}$, $c^s_k$ are the same for the two families of maps and $S(\tau\gamma_s)=S(\tau\delta_s)$, so the corresponding expressions in \eqref{multi} differ by $\sum_{s,k}c^s_k(S(\widetilde\nu^s_k)-S(\nu^s_k))$. Since the $a^s_k$ are obtained by grouping the terms of the same partition $(a_{\mathbf i})$ for all $s$, we have
\[
 \frac1n\sum_{s,k}c^s_k\|\nu^s_k-\widetilde\nu^s_k\|
 \le \frac{C}{n}\sum_{b\in\mathcal X}\sum_{s,\mathbf i}
        |\tau(a_{\mathbf i}(\gamma_s(b)-\delta_s(b)))|
 \le C|\mathcal X|\epsilon
\]
for some $C$ depending only on the basis. Since $\sum_{s,k}c^s_k=n$, the sum of the weights divided by $n$ for which the distance exceeds $\sqrt\epsilon$ is at most $C|\mathcal X|\sqrt\epsilon$. The assertion now follows by the uniform continuity and boundedness of $S$ on the state space of $F$.
\end{proof}

It is important in this lemma that a \emph{single} partition of the unity occurs in all the terms of the sum over $s$. We give two simple observations which will enable us to apply it. For a trace-preserving endomorphism $\Phi$ of $M$, $z=z^*\in M$ and integers $L,b\ge1$ put
\[
 \Delta_{L,b}(\Phi,z)=\sup_{(p_i)}
       \frac1L\sum_{j=0}^{L-1}\sum_i|\tau(p_i\Phi^{jb}(z))|,
\]
where the supremum is over all finite positive partitions of the unity. Since $\sum_i|\tau(p_i x)|\le\|x\|_1$ for $x=x^*$, by $-|x|\le x\le|x|$, we have
\begin{equation}\label{stable}
 |\Delta_{L,b}(\Phi,z)-\Delta_{L,b}(\Psi,z')|
       \le \max_{0\le j<L}\|\Phi^{jb}(z)-\Psi^{jb}(z')\|_2 .
\end{equation}
Averaging over arithmetic progressions gives
\begin{equation}\label{unsigned}
  \delta_\Phi(z):=\lim_{n\to\infty}\Delta_{n,1}(\Phi,z)
                        =\inf_{L,b\ge1}\Delta_{L,b}(\Phi,z).
\end{equation}
Indeed, for a fixed partition the average over $s+jb$, $0\le j<L$, is bounded by $\Delta_{L,b}$ by projecting onto $\Phi^s(M)$ and pulling back. Average over $0\le s<n$. The end terms cost at most $2Lb\|z\|/n$, so the upper limit is at most the infimum, which is at most the lower limit by taking $b=1$.

We record the resulting approximation criterion. For any sequence of finite dimensional subalgebras $Q_j\subset M$,
\begin{equation}\label{ratecriterion}
 \delta_\Phi(x-E_{Q_j}x)\longrightarrow0\quad(x=x^*\in M)
       \quad\Longrightarrow\quad
 \cnt(\Phi)=\cs(\Phi)=\lim_j H(\Phi,Q_j).
\end{equation}
Indeed, for a unital completely positive map $\gamma:F\to M$ compare the first $n$ translates of $\gamma$ and $E_{Q_j}\gamma$ in Lemma~\ref{compare}. The composition of $\tau$ with each of these maps is $\tau\gamma$. For each basis element $b$ the error in its hypothesis tends as $n\to\infty$ to $\delta_\Phi(\gamma(b)-E_{Q_j}\gamma(b))$. Thus for every $\epsilon>0$ and all large $j$ these errors are below $\epsilon$ for large $n$, simultaneously on the finite basis. The rate $H(\Phi,E_{Q_j}\gamma)$ is at most $H(\Phi,Q_j)$ by monotonicity. Hence $H(\Phi,\gamma)\le\liminf_j H(\Phi,Q_j)$ on letting $\epsilon\to0$. Take the supremum and use $H(\Phi,Q_j)\le\cs(\Phi)\le\cnt(\Phi)$.

\begin{lemma}\label{transfer}
Fix a free ultrafilter $\omega$ on $\mathbb N$ and let $(\phi_a)_{a\ge1}$ be a sequence of trace-preserving endomorphisms of $M$. For $z=z^*$ put $Z_j=(\phi_a^{jb}(z))_\omega$ in the tracial ultrapower. Then
\[
  \lim_{a\to\omega}\Delta_{L,b}(\phi_a,z)
          \le \max_{\varepsilon\in\{-1,1\}^L}
              \left\|L^{-1}\sum_{j=0}^{L-1}\varepsilon_j Z_j\right\| .
\]
In particular, if in a faithful representation of the algebra generated by the $Z_j$ there are projections $P_j$ with $(1-P_j)Z_j(1-P_j)=0$, the right side is at most
$2\|z\|\,\|\sum_{j<L}P_j\|^{1/2}/\sqrt L$.
\end{lemma}
\begin{proof}
For each $a$ choose a partition within $1/a$ of the supremum. Group its members $p$ according to the signs of the $L$ numbers $\tau(p\phi_a^{jb}(z))$, assigning either sign at zero. The resulting $2^L$ positive contractions, allowing zero, give a partition $(p_\varepsilon)$ in the ultrapower. The left side equals
$\sum_\varepsilon\tau_\omega(p_\varepsilon L^{-1}\sum_j\varepsilon_j Z_j)$, bounded by the right side since $\sum_\varepsilon\tau_\omega(p_\varepsilon)=1$. For the last assertion, on each unit vector $\xi$ the zero compression gives
\[
 \sum_{j<L}|\langle Z_j\xi,\xi\rangle|
 \le 2\|z\|\sum_{j<L}\|P_j\xi\|
 \le 2\|z\|\sqrt{L\big\|\textstyle\sum_{j<L}P_j\big\|}.
\]
Since the signed sums are self-adjoint, their norms are the suprema of $|\langle\,\cdot\,\xi,\xi\rangle|$ over the unit vectors $\xi$, and the assertion follows.
\end{proof}

\section{The entropy of an endomorphism and its inner perturbations}\label{rangeproof}

Let $M$ be a type $\mathrm{II}_1$ factor with separable predual. For an endomorphism $\rho$ of $M$ of finite index we shall use the notations
\[
 D_j(\rho)=\rho^j(M)'\cap M,\qquad
 D_\infty(\rho)=\Big(\bigcup_{j\ge1}D_j(\rho)\Big)'',\qquad
 d(\rho)=\lim_{j\to\infty}j^{-1}H(D_j(\rho)).
\]
The algebras $D_j(\rho)$ are finite dimensional since $[M:\rho^j(M)]=[M:\rho(M)]^j<\infty$ \cite{J}. We first justify the last definition.

\begin{proposition}\label{core}
Let $\Phi$ be an endomorphism of $M$ with $[M:\Phi(M)]<\infty$, and write $D_j=D_j(\Phi)$, $D_\infty=D_\infty(\Phi)$. Then
\begin{equation}\label{bounds}
 H(D_1)\ \le\ d(\Phi)=\sup_{r\ge1}\frac{H(D_r)}r
       =H(\Phi|_{D_\infty})=\cnt(\Phi|_{D_\infty})\ \le\ \tfrac12\ln[M:\Phi(M)].
\end{equation}
We have $\cs(\Phi)\ge d(\Phi)$. Moreover, if $\bigcap_j\Phi^j(M)$ contains an abelian subalgebra $A_0$ with $\Phi(A_0)=A_0$, on which $\Phi$ acts as a bilateral Bernoulli shift of entropy $t$, $0\le t\le+\infty$, then
\begin{equation}\label{lower}
                       \cnt(\Phi)\ge\cs(\Phi)\ge d(\Phi)+t .
\end{equation}
\end{proposition}
\begin{proof}
We have $\Phi(D_j)\subset D_{j+1}$, so the restriction makes sense. Since the expectation of $D_a$ onto the factor $\Phi^a(M)$ is scalar, $D_a$ and $\Phi^a(D_b)$ commute and have product trace. Their join lies in $D_{a+b}$. Additivity of $H$ on tracial tensor products and monotonicity under inclusion show that $H(D_j)$ is superadditive. Hence the limit defining $d(\Phi)$ exists and equals the indicated supremum.

For $Q=\Phi^r(M)$ take a partition of the unity into minimal projections $p_i$ of $D_r$ with traces $s_i$. Additivity of left $Q$-dimension on $L^2(M)=\bigoplus_i p_iL^2(M)$ gives
\begin{equation}\label{dim}
       [M:\Phi(M)]^r=[M:Q]=\sum_i \frac{[M_{p_i}:Qp_i]}{s_i}
                                    \ \ge\ \sum_i\frac1{s_i}.
\end{equation}
Indeed the left $M_{p_i}$-dimension of $p_iL^2(M)$ is $1/s_i$, and restriction to $Qp_i$ multiplies it by the corner index. Jensen's inequality gives $2H(D_r)=\sum_i s_i\ln(s_i^{-2})\le\ln[M:Q]$.

The translates at times $0,r,2r,\ldots$ of the abelian algebra generated by the $p_i$ are independent and commute. Use the partition into their joint atoms in \eqref{csjoint} with trivial indices at intermediate times. Each selected time contributes $H(D_r)$, so the entropies of $\Phi$ on $D_\infty$ and on $M$ are at least $H(D_r)/r$. If $A_0$ is as in the statement, take a finite partition of the base of the Bernoulli shift, of entropy $t'\le t$, and adjoin to this abelian algebra the projections given by $r$ consecutive coordinates of the partition. The translates of the algebra so obtained by powers of $\Phi^r$ still commute and are independent. Indeed $A_0\subset\Phi^j(M)$ for every $j$, so that each $D_j$ commutes with $A_0$ and has product trace with it. This gives a rate of at least $H(D_r)/r+t'$. Taking the supremum over $r$ and over the finite partitions of the base we obtain \eqref{lower}.

For the reverse estimate on $D_\infty$ apply \eqref{ratecriterion} there with $Q_j=D_j$. Its hypothesis holds since $\delta_\Phi(z)\le\|z\|_1$ and $E_{D_j}$ tends to the identity in $L^2(D_\infty)$. The algebras $D_j,\Phi(D_j),\ldots,\Phi^{n-1}(D_j)$ are contained in $D_{n+j}$, so that $H(\Phi,D_j)\le\lim_nn^{-1}H(D_{n+j})=d(\Phi)$. This proves \eqref{bounds}.
\end{proof}

Let $\psi=(\Ad u)\rho$, $u\in\U(M)$, and put $W_0=1$, $W_j=u\rho(u)\cdots\rho^{j-1}(u)$ for $j\ge1$. Then
\begin{equation}\label{product}
 \psi^j=(\Ad W_j)\rho^j,\qquad D_j(\psi)=W_j D_j(\rho)W_j^* .
\end{equation}
Since $\rho^j(u)$ commutes with $D_j(\rho)$, the isomorphisms $\Ad W_j$ of $D_j(\rho)$ onto $D_j(\psi)$ coincide on their common domains. By taking their union and extending by continuity we obtain an isomorphism of $D_\infty(\rho)$ onto $D_\infty(\psi)$ which carries $\rho|_{D_\infty(\rho)}$ into $\psi|_{D_\infty(\psi)}$, as $W_{j+1}=u\rho(W_j)$. In particular $d(\psi)=d(\rho)$ and $H(\psi)\ge d(\rho)$.

We have the following converse to the inequality just proved.

\begin{theorem}\label{main}
Let $M$ be a type $\mathrm{II}_1$ factor with separable predual, $N\subset M$ a subfactor of finite index and $\rho$ an isomorphism of $M$ onto $N$. Then
\[
            \{H((\Ad u)\rho)\mid u\in\U(N)\}=[d(\rho),+\infty].
\]
More precisely, for any $0\le t\le+\infty$ there exists a unitary $u\in N$ such that, putting $\theta=(\Ad u)\rho$, we have
\[
                     H(\theta)=\cnt(\theta)=d(\rho)+t .
\]
If $N\ne M$, or if $N=M$ and $\rho^j$ is outer for all $j\ge1$, we can take $\theta$ ergodic.
\end{theorem}

We prove Theorem~\ref{main} in $\S\S$\ref{cyc}--\ref{cut}. The endomorphism $\theta$ will be the limit of a sequence $\theta_n=(\Ad w_n)\rho$, $w_n\in\U(N)$, where $\theta_n$ permutes cyclically a finite partition of the unity in $N$, these partitions being finer and finer. The refinement of the partition is made in $\S$\ref{cyc}. In $\S$\ref{free} we make a further perturbation, after which the averages of the translates of any given element depend, up to a small error, only on its expectation onto a finite dimensional algebra $B$, described in terms of the partition and of the operators intertwining the powers of $\rho$. In $\S$\ref{limit} we pass to the limit and in $\S$\ref{cut} we compute the entropy of $\theta$ on these algebras. We call $\rho$ \emph{proper} if $\rho(M)\ne M$, and \emph{aperiodic} if $\rho(M)=M$ and all the powers $\rho^j$, $j\ge1$, are outer.

If $M=R$ and $\rho$ is an aperiodic automorphism, the theorem follows also from the result of Connes \cite{C75} that any two aperiodic automorphisms of $R$ are conjugate up to an inner perturbation, since for every $t\in[0,+\infty]$ there is an ergodic automorphism of this kind with $H=\cnt=t$.

Since $\cnt((\Ad u)\rho)\ge H((\Ad u)\rho)\ge d(\rho)$ for $u\in\U(N)$, the theorem gives the same interval for $\cnt$. For the set $\Ee(N\subset M)$ of entropies of isomorphisms onto a prescribed range we obtain
\[
   \Ee(N\subset M)=\bigcup_{\rho:M\simeq N}[d(\rho),+\infty].
\]
In particular zero occurs precisely when there is such a $\rho$ with all $D_j(\rho)$ scalar, by \eqref{bounds}.

Let now $M=R$ and put $C=N'\cap M$. We shall use the following consequence of a theorem of Vaes. We denote by $\Ha_\psi$ the $M$--$M$ bimodule ${}_\psi L^2(M)_M$. Thus $\Ha_\psi\Ha_\varphi=\Ha_{\varphi\circ\psi}$, with the convention of \cite[Notation~0.1 and the remarks following it]{V} for the relative tensor product.

\begin{lemma}\label{start}
Let $N$ be a subfactor of finite index of the hyperfinite type $\mathrm{II}_1$ factor $M=R$ and $C=N'\cap M$. There is an isomorphism $\rho_0:M\to N$, with all positive powers outer when $N=M$, such that for every $\psi=(\Ad w)\rho_0$ with $w\in\U(N)$ and every $j\ge1$, writing $D_j=D_j(\psi)$,
\[
       D_j=C\vee\psi(C)\vee\cdots\vee\psi^{j-1}(C)
                 \simeq C^{\otimes j}
\]
with its product trace.
\end{lemma}
\begin{proof}
If $N=M$, take $\rho_0$ to be a bilateral tensor shift. All $D_j$ are scalar. Every nonzero power is outer since it moves distant tensor coordinates, whereas an inner automorphism acts asymptotically trivially on them.

Suppose $N\ne M$. Choose an isomorphism $\eta_0:M\to N$, which exists since $N$ is also a separable hyperfinite $\mathrm{II}_1$ factor. View it as an endomorphism of $M$. Choose an automorphism whose class has infinite order in $\operatorname{Out}(M)$, for instance a bilateral tensor shift. By Vaes's free fusion theorem \cite[Thm.~5.1]{V} we can conjugate it to an automorphism $\gamma$ whose cyclic fusion algebra is free from the fusion algebra generated by $\Ha_{\eta_0}$ and its conjugate. These algebras are countable since finite fusion products have finite length. Freeness means that alternating words of nontrivial simple objects are simple and two such words are equivalent exactly when they agree syllable by syllable \cite[Def.~0.2]{V}.

Write $\Ha_{\eta_0}=\bigoplus_s m_s X_s$ with $X_s$ distinct irreducibles. No $X_s$ is the unit, since the full module has right dimension one and a unit summand would exhaust this dimension and force index one. Put $\rho_0=\eta_0\circ\gamma$ and $g=\Ha_\gamma$. Then the simple summands of $\Ha_{\rho_0^j}$ are
\[
                 gX_{s_1}\cdots gX_{s_j},
          \qquad\text{of multiplicity }\prod_{l=1}^j m_{s_l}.
\]
Their endomorphism algebra has vector-space dimension $(\sum_s m_s^2)^j=(\dim C)^j$. This algebra is exactly $\rho_0^j(M)'\cap M$. This dimension is unchanged on replacing $\rho_0$ by $\psi$, by \eqref{product}. The join in the statement already lies in $D_j$ by commutation and independence, so dimensions give equality.
\end{proof}

\begin{corollary}\label{range}
Let $N\subset R$ be a subfactor of finite index of the hyperfinite type $\mathrm{II}_1$ factor and put $C=N'\cap R$. Then
\[
              \Ee(N\subset R)=[H(C),+\infty].
\]
If $\rho_0$ is as in Lemma~\ref{start}, for any $0\le t\le+\infty$ there exists $u\in\U(N)$ such that $\theta=(\Ad u)\rho_0$ is ergodic and $H(\theta)=\cnt(\theta)=H(C)+t$.
\end{corollary}
\begin{proof}
For any $\rho:R\simeq N$ we have $D_1(\rho)=C$ so that $d(\rho)\ge H(C)$. But Lemma~\ref{start} gives $H(D_j(\rho_0))=jH(C)$, whence $d(\rho_0)=H(C)$. The assertion follows by Theorem~\ref{main}.
\end{proof}

\begin{corollary}\label{below}
If $N\subset R$ is a subfactor with $1<[R:N]<4$, then $\Ee(N\subset R)=[0,+\infty]$. For the Jones subfactors $R_\lambda\subset R$ at all indices $\alpha=\lambda^{-1}$ as in \eqref{ppindices}, with $b(\alpha)$ as in \eqref{ppbval}, we have
\begin{align}
 H(\rho_\lambda)=H(\sigma_\lambda)
   &=\tfrac12 H(R\mid R_\lambda)=b(\alpha),\label{link}\\
 \{H((\Ad u)\sigma_\lambda)\mid u\in\U(R_\lambda)\}
   &=[b(\alpha),+\infty], \notag\\
 \Ee(R_\lambda\subset R)&=
 \begin{cases}
 [0,+\infty],& \alpha\le4,\\
 [b(\alpha),+\infty],& \alpha>4 .
 \end{cases}\notag
\end{align}
\end{corollary}
\begin{proof}
If $C\ne\C$, then by \eqref{dim} for $r=1$ we have $[R:N]\ge\sum_i1/s_i\ge4$. Thus $C=\C$ for index less than four. For the Jones subfactor, $R_\lambda'\cap R=\C$ also at four, whereas for $\alpha>4$ it is generated by a projection of trace $s$, by \cite[Cor.~5.3 and its proof]{PP}. The same corollary gives the relative entropy in \eqref{link}. The assertions on $\Ee(N\subset R)$ and $\Ee(R_\lambda\subset R)$ now follow from Corollary~\ref{range}.

The equalities between $H(\rho_\lambda)$, $H(\sigma_\lambda)$ and $\tfrac12H(R\mid R_\lambda)$ in \eqref{link} are due to Pimsner and Popa \cite{PP} and to Choda \cite[Example~2, $k=1$]{Ch91}, and $H(\rho_\lambda)=b(\alpha)$ by Theorem~\ref{ppmain}.

Finally $e_i\in D_{i+2}(\sigma_\lambda)$ for all $i\ge0$. Thus $D_\infty(\sigma_\lambda)=R$, and $d(\sigma_\lambda)=H(\sigma_\lambda)$ by Proposition~\ref{core}. The assertion on the entropies of the inner perturbations of $\sigma_\lambda$ is now Theorem~\ref{main}.
\end{proof}

For $\alpha\le4$ the isomorphism $\rho_0$ of Lemma~\ref{start} onto $R_\lambda$ cannot be an inner perturbation of $\sigma_\lambda$, since $D_2(\rho_0)=\C$ whereas $e_0\in D_2(\sigma_\lambda)$. Also, for a proper irreducible range our endomorphisms of entropy zero cannot admit a generating sequence satisfying St{\o}rmer's commuting square and entropy rate hypotheses, which give $H(\theta)\ge\tfrac12\ln[R:N]$ \cite[Def.~10.7, Thm.~10.8 and Cor.~10.9]{St}. Endomorphisms of $R$ of index two and entropy zero were obtained before among the binary shifts \cite{NST}.

By the bilateral extension of an endomorphism $\sigma$ of $R$ we mean the automorphism induced by $\sigma$ on the inductive limit, with its trace, of the sequence $R\overset{\sigma}{\longrightarrow}R\overset{\sigma}{\longrightarrow}\cdots$. Thus the bilateral extension of $\sigma_\lambda$ is $\rho_\lambda$.

\begin{corollary}\label{halves}
There are two endomorphisms of $R$ of index four and entropy $\ln2$ whose bilateral extensions are conjugate, and for which the least entropies of isomorphisms onto their respective ranges are $0$ and $\ln 2$.
\end{corollary}
\begin{proof}
Take $\sigma_{1/4}$ and the shift $\beta(x)=1\otimes x$ on $R=\overline{\bigotimes}_{j\ge0}(M_2(\C),\tr_2)$. Their bilateral extensions are conjugate by Theorem~\ref{ppmain}. Indeed the relation $\Rr_{(1/2,1/2)}$ consists of all finite changes of the coordinates, so that $\theta_{(1/2,1/2)}$ is the bilateral shift on the infinite tensor product of the algebras $M_2(\C)$. For $\beta$ the range is the tail starting at $1$, of index four, and the first $j$ factors form $D_j(\beta)$, so $d(\beta)=H(\beta)=\ln2$ by Proposition~\ref{core}. Since the relative commutants of the two ranges are $\C$ and $M_2(\C)$, respectively, the least entropies are $0$ and $\ln2$ by Corollaries~\ref{range} and~\ref{below}.
\end{proof}

\section{Cyclic partitions and intertwiners}\label{cyc}

We turn to Theorem~\ref{main}. Throughout $\S\S$\ref{cyc}--\ref{cut} we fix a finite-index endomorphism $\rho$ of an arbitrary separable $\mathrm{II}_1$ factor $M$ and write $N=\rho(M)$. Every map $\Phi$ used in the construction has the form $(\Ad w)\rho$ with $w\in\U(N)$.

\partproof{Refining a partition}
A tower of height $m$ for $\Phi$ with law $q$ of full support on a finite alphabet $K$ is a partition of the unity into projections in $N$ satisfying
\[
 p_{w,i},\quad w\in K^m,\quad 0\le i<m,\qquad
 \tau(p_{w,i})=q^{\otimes m}(w)/m,\qquad
 \Phi(p_{w,i})=p_{w,i+1\bmod m}.
\]
Its levels and letters are $e_i=\sum_w p_{w,i}$ and $X_a=\sum_{w,i:w_i=a}p_{w,i}$. (In $\S\S$\ref{cyc}--\ref{cut} there are no Jones projections, and $e_i$ will always denote the levels of a tower.) We say that a unitary $u$ is supported on a projection $e$ if $u(1-e)=(1-e)u=1-e$.

\begin{lemma}\label{refine}
Let $\Phi$ have the above tower. Let $\pi:K'\to K$ send the full-support law $q'$ to $q$ and let $h=km$ with $k\ge3$. There is a $\psi=(\Ad u)\Phi$, $u\in\U(N)$ supported on $e_0$, with a tower $(p'_{W,c})$, $W\in(K')^h$, $0\le c<h$, of height $h$ and law $q'$, such that for all $W$ and all $0\le b<k$, $0\le i<m$,
\begin{equation}\label{compat}
 p'_{W,bm+i}\le p_{w,i},\qquad
 w_j=\pi(W_{bm+j})\quad(0\le j<m).
\end{equation}
For any given finite list $\mathcal X$ of contractions in $M$ we can choose $\psi$ and the new tower so that the blocks $g_b=\sum_{W,i<m}p'_{W,bm+i}$, $b\in\Z/k\Z$, and the elements
\begin{equation}\label{adjacent}
 R(x)=\sum_{b\in\Z/k\Z}(g_{b+1}xg_b+g_{b-1}xg_b)\quad\text{satisfy}\quad
 \sum_{x\in\mathcal X}\|R(x)\|_2^2\le 2|\mathcal X|/(k-1).
\end{equation}
\end{lemma}
\begin{proof}
Split each $p_{w,0}$ in $N$ into $k$ projections $r_{w,b}$ of equal trace, $b\in\Z/k\Z$, and set $g_b=\sum_{w,i<m}\Phi^i(r_{w,b})$. These projections have sum $1$, so the corners $g_cxg_b$ are mutually orthogonal in $L^2(M)$. Permute now the names $b$ at random, by the same permutation for all $w$. Since $k\ge3$, two given distinct blocks become adjacent in $\Z/k\Z$ with probability $2/(k-1)$. Thus the expectation of $\sum_{x\in\mathcal X}\|R(x)\|_2^2$ is
\[
 \frac2{k-1}\sum_{x\in\mathcal X}\sum_{c\ne b}\|g_cxg_b\|_2^2\le\frac{2|\mathcal X|}{k-1},
\]
and some permutation satisfies \eqref{adjacent}. Also $\|R(x)\|\le2\|x\|$, since for each of the two signs the terms of the sum have orthogonal left supports and orthogonal right supports.

After this renaming, split $r_{w,b}$ into $r_{W,b}$ for the compatible $W$ in \eqref{compat}, with traces $(q')^{\otimes h}(W)/h$. The traces sum correctly by the marginal law. Put $p'_{W,bm+i}=\Phi^i(r_{W,b})$, so that $\sum_{W,i<m}p'_{W,bm+i}$ is the $g_b$ already chosen. Both $(\Phi^m(r_{W,b}))_{W,b}$ and $(r_{W,b+1})_{W,b}$ partition $e_0$ in $N$ with matching traces. Conjugate the former to the latter by a unitary in $e_0Ne_0$, extended by the identity. The images of the other levels are unchanged. Thus $\psi$ permutes the new projections cyclically for each $W$, and it still cycles the old levels.
\end{proof}

\partproof{The relative commutant associated to a return}
For $\psi=(\Ad w)\rho$, $w\in\U(N)$, and integers $a,b\ge0$ write
\[
 \I_{a,b}(\psi)=\{x\in M:\psi^a(y)x=x\psi^b(y)\text{ for all }y\in M\}.
\]
These spaces are finite dimensional. Indeed let $p\in D_a(\psi)$ and $q\in D_b(\psi)$ be minimal projections. If $x,y\in p\,\I_{a,b}(\psi)q$, then $xy^*\in\C p$ and $y^*y\in\C q$. From $x\,y^*y=xy^*\,y$ it follows that $x\in\C y$ if $y\ne0$. Thus each of the finitely many corners $p\,\I_{a,b}(\psi)q$ has dimension at most one.

We use the following observation on corners. Let $p\in M$ be a nonzero projection and let $x\in\psi^a(p)M\psi^b(p)$ satisfy $\psi^a(y)x=x\psi^b(y)$ for all $y\in pMp$. Then $x=\psi^a(p)\widetilde x=\widetilde x\psi^b(p)$ for some $\widetilde x\in\I_{a,b}(\psi)$. Indeed choose partial isometries $t_1=p,t_2,\ldots,t_l$ in $M$ with $t_r^*t_r\le p$ and $\sum_rt_rt_r^*=1$, and put $\widetilde x=\sum_r\psi^a(t_r)x\psi^b(t_r)^*$. For $y\in M$ we have $yt_r=\sum_st_s(t_s^*yt_r)$ with $t_s^*yt_r\in pMp$, whence
\[
 \psi^a(y)\widetilde x=\sum_{r,s}\psi^a(t_s)\,x\,\psi^b(t_s^*yt_rt_r^*)=\widetilde x\psi^b(y).
\]
Since $pt_r=0$ for $r\ge2$, we have $\psi^a(p)\widetilde x=x$.

Let $A$ be the new tower algebra generated by the $p'_{W,c}$, and keep the \emph{old} levels $e_i$. Then $\psi(A)=A$ and $\psi^m(g_b)=g_{b+1}$. In $\S$\ref{free} we shall perturb $\psi$ further, by a unitary of the form $1-e_0+\psi(v)$ with $v$ a unitary in $e_{m-1}Me_{m-1}$. For the $m$th power of the map the effect is that of $\sum_{i<m}\psi^{i+1}(v)$, whose $i$th term is a unitary on the level $e_i$. In order that the new partition be left fixed we require $v$ to commute with $A$. Accordingly, set
\begin{equation}\label{pi}
 P=e_{m-1}(A'\cap M)e_{m-1},\qquad
 \pi_s(y)=\sum_{i=0}^{m-1}\psi^{sm+i+1}(y),\qquad
 B_s=\pi_s(P)'\cap M,\quad B=B_0.
\end{equation}
Since $M$ is a factor, $P$ is the direct sum of the factors $pMp$, where $p$ runs over the atoms of $A$ under $e_{m-1}$. Each $\pi_s$ is a unital homomorphism of $P$ into $M$, with the $i$-th summand supported on $\psi^{sm+i+1}(e_{m-1})=e_i$. We have $\pi_s=\psi^{sm}\pi_0$. Since $\psi^m(P)\subset P$, we have $\pi_{s+1}(P)\subset\pi_s(P)$, so the $B_s$ increase. They contain $A$, since $\psi(A)=A$ and $P$ commutes with $A$. The preceding observation gives
\begin{equation}\label{B}
 B=\spn\{e_i a x e_l:0\le i,l<m,\ a\in A,\ x\in\I_{i+1,l+1}(\psi)\}.
\end{equation}
Indeed let $z\in B$. It commutes with $\pi_0(p)$ for the atoms $p$ of $A$ under $e_{m-1}$, which have sum $e_{m-1}$. Hence
\[
                  e_i z e_l=\sum_p\psi^{i+1}(p)\,z\,\psi^{l+1}(p).
\]
Each summand intertwines $\psi^{i+1}$ and $\psi^{l+1}$ on $pMp$, so it is of the form $\psi^{i+1}(p)x$ with $x\in\I_{i+1,l+1}(\psi)$, and $\psi^{i+1}(p)\in A$. Conversely, if $y\in P$ then $\psi^{i+1}(y)$ commutes with $A$, and for $a$, $x$ as in \eqref{B}
\[
 \pi_0(y)e_iaxe_l=e_ia\psi^{i+1}(y)xe_l=e_iax\psi^{l+1}(y)e_l=e_iaxe_l\pi_0(y).
\]
The same argument with exponents $sm+i+1$ and $rm+l+1$ shows that for any $s,r$ the space of the $z\in M$ with $\pi_s(y)z=z\pi_r(y)$, $y\in P$, is spanned by the $e_iaxe_l$ with $a\in A$, $x\in\I_{sm+i+1,rm+l+1}(\psi)$. In particular it is finite dimensional.

\begin{lemma}\label{prefix}
Let $\theta=(\Ad u)\psi$ with $u\in\U(N)$ supported on $e_0$. The right side of \eqref{B} is unchanged on replacing $\psi$ by $\theta$, even if $\theta$ does not preserve $A$.
\end{lemma}
\begin{proof}
The levels are still cycled. Put $W_j=u\psi(u)\cdots\psi^{j-1}(u)$. Formula \eqref{product}, with $\psi,\theta$ in place of $\rho,\psi$, gives $\I_{i+1,l+1}(\theta)=W_{i+1}\I_{i+1,l+1}(\psi)W_{l+1}^*$. For $j<m$ the unitary $\psi^j(u)$ is supported on $e_j$. Hence $e_iW_{i+1}=e_i\psi^i(u)$ and $W_{l+1}^*e_l=\psi^l(u)^*e_l$. Since $u=\psi(v)$ for a unitary $v\in M$, we have $\psi^i(u)x=x\psi^l(u)$ for every $x\in\I_{i+1,l+1}(\psi)$. Consequently
\[
 e_i W_{i+1}xW_{l+1}^* e_l
   =e_i\psi^i(u)x\psi^l(u)^* e_l=e_i x e_l .
\]
Multiplication on the left by $a\in A$ now gives the assertion since $a$ commutes with $e_i$.
\end{proof}

\section{A consequence of relative freeness}\label{free}

We use here the relative freeness theorem of \cite{P14} to choose the second perturbation, the one which leaves the new partition fixed.

\partproof{Relative freeness}
Fix a free ultrafilter $\omega$ on $\mathbb N$. Suppose $\mathcal M$ is a separable $\mathrm{II}_1$ factor, $Q\subset\mathcal M$ a diffuse von Neumann subalgebra and $\D=Q'\cap\mathcal M$ finite dimensional. In the tracial ultrapower $\mathcal M^\omega$, with its canonical trace and the corresponding expectation $E_\D$, there is a Haar unitary $V\in Q^\omega$ such that
\begin{equation}\label{reduced}
 E_\D(a_0 V^{l_1} a_1\cdots V^{l_r} a_r)=0,\qquad
 r\ge1,\quad l_i\in\Z\setminus\{0\},\quad
 a_i\in\mathcal M,\quad a_1,\ldots,a_{r-1}\perp\D .
\end{equation}
Note that any $V\in Q^\omega$ commutes with $\D$. To prove \eqref{reduced} we apply \cite[Thm.~4.3]{P14}. In the notation of \cite[1.5]{P14} we have $Q\nprec_{\mathcal M}\D$, since no nonzero corner of $Q$ embeds in the finite dimensional algebra $\D$. Moreover $(Q^\omega)'\cap\mathcal M^\omega=\D^\omega=\D$ \cite[1.6]{P14}. Thus $Q^\omega$ belongs to the class $\mathcal Q_u$ of \cite[(4.1.1)]{P14}, by \cite[Prop.~4.2, $2^\circ$]{P14}. Apply \cite[Thm.~4.3]{P14} to the linear span of a countable subset of $\mathcal M\ominus\D$ whose intersection with each ball of $\mathcal M\ominus\D$ is $2$-norm dense in that ball, and choose a Haar unitary $V$ in a diffuse abelian subalgebra of the algebra so obtained. By multilinearity and bounded $L^2$ approximation this gives \eqref{reduced} when each of $a_0,a_r$ is $1$ or orthogonal to $\D$. The endpoints may then be arbitrary by splitting them over $\D$ and using bimodularity. The same rule holds with centered bounded functions of $V$ in place of its nonzero powers, again by bounded $L^2$ approximation.

In $\Ha=L^2(W^*(\mathcal M,V))$ let $\K$ be the closed span of the words in \eqref{reduced} with $a_0\in\D$. Then $\K$ reduces left multiplication by $\D$ and
\begin{equation}\label{K}
          a\K\perp\K\quad(a\in\mathcal M\ominus\D),
                 \qquad V\K^\perp\subset\K .
\end{equation}
For the first assertion the coefficient at the junction of two words is centered over $\D$. For the second, constants and words with $a_0\perp\D$ are orthogonal to $\K$ by the same rule, and span its complement. Indeed one reduces products by splitting internal coefficients over $\D$, moving the $\D$ part through $V$ and combining powers. Prepending $V$ sends each of these vectors into $\K$.

\partproof{The estimate for one refinement}
We now perturb $\psi$ by a unitary commuting with $A$. The aim is to make the translates of $x-E_Bx$ have small averages in the sense of \eqref{unsigned}. The spacing of the translates is the old height $m$.

The orthogonality argument below is related to that used by Choda in \cite[Lemma~3.2 and the proof of Theorem~3.1]{Ch96}. The additional difficulty here is that the freeness is relative to a finite dimensional algebra of matrices over $M$, denoted $\D$ in the proof, whose entries may involve nonzero intertwiners between distinct powers of the endomorphism.

\begin{proposition}\label{sqrt}
Let $\psi$ be given by Lemma~\ref{refine} for a finite list $\mathcal X$ of self-adjoint contractions, let $m$ be the old height, $A$ the new tower algebra and $B$ as in \eqref{pi}. Suppose that $2\le L<k$ and $2|\mathcal X|/(k-1)\le1/L$, so that $\|R(x)\|_2\le1/\sqrt L$ for $x\in\mathcal X$ by \eqref{adjacent}. Then there exists $u\in\U(N)$ supported on $e_0$ and commuting with $A$ such that $\phi=(\Ad u)\psi$ satisfies
\begin{equation}\label{test}
       \Delta_{L,m}(\phi,x-E_B x)<10/\sqrt L,\qquad x\in\mathcal X .
\end{equation}
\end{proposition}
\begin{proof}
Apply \eqref{reduced} in $\mathcal M=M_L(M)$ with
\[
 Q=\{\operatorname{diag}(\pi_0(y),\ldots,\pi_{L-1}(y)):y\in P\}.
\]
This algebra is diffuse, and \S\ref{cyc} gives finite dimensionality of $\D=Q'\cap\mathcal M$. Write $\D_{sr}$ for its $s,r$ entry space, so $\D_{ss}=B_s$. The off-diagonal spaces may be nonzero. Put $y_b=\psi^{-1}(e_0g_b)$ in $P$. It belongs to the center of $P$ since $\psi$ permutes $A$, and $\pi_s(y_b)=g_{b+s}$ since $\pi_0(y_b)=\sum_{i<m}\psi^i(e_0g_b)=g_b$. Thus the $g_b$ are central in every $B_s$, and
\begin{equation}\label{band}
       a\in\D_{sr}\quad\Longrightarrow\quad
       a=\sum_b g_{b+s-r}\,a\,g_b
\end{equation}
with block indices modulo $k$. Indeed $g_{b+s}a=ag_{b+r}$ for all $b$.

Write $V=\operatorname{diag}(V_s)$, $V_s=\pi_s(v)$, $v\in\U(P^\omega)$. Let $E_{sr}$ denote the scalar matrix units. The $00$ corner of $W^*(\mathcal M,V)$ acts faithfully by left multiplication on $\Ha_0=E_{00}\Ha$. It contains $M$ and the unitaries $V_s=E_{0s}VE_{s0}$. Put $\K_s=E_{0s}\K\subset\Ha_0$. Then
\begin{equation}\label{Ks}
 V_s\K_s^\perp\subset\K_s,\qquad
 x\K_r\perp\K_s\quad\text{if }x\in M,\ x\perp\D_{sr}.
\end{equation}
Indeed $E_{ss}\in\D$ reduces $\K$. Hence $E_{s0}$ maps $\K_s$ into $\K$ and its complement in $\Ha_0$ into $\K^\perp$. On $\Ha_0$ we have $E_{s0}V_s=VE_{s0}$ and $E_{s0}x=(E_{sr}\otimes x)E_{r0}$, and $E_{sr}\otimes x\perp\D$ if $x\perp\D_{sr}$. Thus \eqref{Ks} follows from \eqref{K}. Since $L<k$, \eqref{band} gives $1\perp\D_{sr}$ whenever $s\ne r$. Hence the $\K_s$ are pairwise orthogonal.

Fix $x\in\mathcal X$ and put $z=x-E_Bx-R(x)$. Since $B$ commutes with the $g_b$, $E_Bx$ is block diagonal and $R(x)\perp B$. Thus $z=z^*$, $\|z\|\le4$, $z\perp B$, and $z$ has no entries between adjacent blocks. For $a_j=\psi^{jm}(z)$, $0\le j<L$, the same entries vanish since $\psi^m$ cycles the blocks. Also $a_j\perp B_j$. In fact bimodularity shows that $E_{\psi^{jm}(M)}(B_j)$ commutes with $\pi_j(P)=\psi^{jm}\pi_0(P)$, hence lies in $\psi^{jm}(B)$. For $j\ge1$ this implies $a_j\perp B_{j-1}$ as well. Therefore, setting $\K_{-1}=0$,
\begin{equation}\label{two}
     a_j(\K_{j-1}\oplus\K_j)\perp(\K_{j-1}\oplus\K_j).
\end{equation}
For the two diagonal terms this follows from \eqref{Ks} since $a_j\perp B_j,B_{j-1}$. For the two cross terms note that by \eqref{band} the elements of $\D_{j,j-1}$ and $\D_{j-1,j}$ have entries only between adjacent blocks, where $a_j$ has none. Thus $a_j\perp\D_{j,j-1},\D_{j-1,j}$. This is the point of permuting the blocks in Lemma~\ref{refine}.

Put $W_0=1$, $W_j=V_0\cdots V_{j-1}$ and let $P_j$ be the projection of $\Ha_0$ onto $W_j(\K_{j-1}\oplus\K_j)^\perp$, where the orthogonal complement is taken in $\Ha_0$. These projections are pairwise orthogonal. Indeed for $j<l$ the product $W_j^*W_l=V_j\cdots V_{l-1}$ sends $(\K_{l-1}\oplus\K_l)^\perp$ into $\K_j$, by successive use of \eqref{Ks} and of the orthogonality of consecutive spaces, and $\K_j\perp(\K_{j-1}\oplus\K_j)^\perp$. By \eqref{two}, $Z_j=W_j a_j W_j^*$ satisfies $(1-P_j)Z_j(1-P_j)=0$.

Lift $v$ to unitaries $v_d\in P$, which is possible since $P$ is finite, and put $u_d=1-e_0+\psi(v_d)$, $\phi_d=(\Ad u_d)\psi$. The unitaries $u_d$ lie in $N$, are supported on $e_0$ and commute with $A$. For $0\le i<m$ and $s\ge0$ we have $\psi^{sm+i}(u_d)=1-e_i+\psi^{sm+i+1}(v_d)$. The product of these $m$ factors is $\pi_s(v_d)$. By \eqref{product}
\[
 \phi_d^{jm}=\Ad(\pi_0(v_d)\cdots\pi_{j-1}(v_d))\,\psi^{jm},
\]
hence $(\phi_d^{jm}(z))_\omega=Z_j$. Since $\|z\|\le4$ and $\sum_{j<L}P_j\le1$, Lemma~\ref{transfer} gives an ultralimit at most $8/\sqrt L$ for $\Delta_{L,m}(\phi_d,z)$. By \eqref{stable}, passing from $z$ to $x-E_Bx=z+R(x)$ costs at most $\|R(x)\|_2\le1/\sqrt L$. Thus $\lim_{d\to\omega}\Delta_{L,m}(\phi_d,x-E_Bx)\le9/\sqrt L$ for every $x\in\mathcal X$. Since $\mathcal X$ is finite, there is a $d$ such that \eqref{test} holds with $u=u_d$ for all $x\in\mathcal X$.
\end{proof}

\begin{remark}\label{noband}
If $\I_{a,b}(\psi)=0$ for $a\ne b$, then $\D_{sr}=0$ for $s\ne r$. Indeed the exponents $sm+i+1$ and $rm+l+1$, $0\le i,l<m$, are then distinct, and $\D_{sr}$ is described in $\S$\ref{cyc}. In this case the $\K_s$ are pairwise orthogonal for any $k$ and the cross terms in \eqref{two} give no condition. Thus the proof applies to $z=x-E_Bx$ itself, without \eqref{adjacent}, and the pieces $r_{w,b}$ in Lemma~\ref{refine} may be chosen and numbered arbitrarily.
\end{remark}

\section{The limiting endomorphism}\label{limit}

We construct in this section the endomorphism $\theta$ of Theorem~\ref{main} by an inductive application of Lemma~\ref{refine} and Proposition~\ref{sqrt}.

For $0\le t<\infty$ choose a finite probability law $q$ of Shannon entropy $t$, using one symbol at $t=0$. This is possible by varying a law continuously from a point mass to a uniform law on sufficiently many letters and removing zero weights. Use this alphabet at every stage. For $t=\infty$ use instead $K_n=\{0,1\}^n$ with the uniform law $q_n$ at stage $n\ge1$, forgetting the last bit at each refinement. In the finite case write $K_n=K$, $q_n=q$. Fix a sequence of self-adjoint contractions dense in the self-adjoint unit ball for the $2$-norm. Write $\mathcal X_n$ for the first $n$ terms.

Start at height $m_1=1$ with a partition of the unity in $N$ into projections of traces given by $q_1$, and let $A_1$ be their span. Conjugate their images under $\rho$ onto them by a unitary $w_1\in N$, and put $\theta_1=(\Ad w_1)\rho$. Given $\theta_n=(\Ad w_n)\rho$ and its tower algebra $A_n$ of height $m=m_n$, set $L=L_n=n+1$. Choose $k>L$ with $2n/(k-1)\le1/L$ and $h=m_{n+1}=km$ so large that
\begin{equation}\label{height}
                      h\ge4m,\qquad 16Lm/\sqrt h<1/\sqrt L .
\end{equation}
Apply Lemma~\ref{refine} to $\theta_n$ and $\mathcal X_n$, with the prescribed next law. It gives $\psi=(\Ad u)\theta_n$ and $A=A_{n+1}\supset A_n$, and $\|R(x)\|_2\le1/\sqrt L$ on $\mathcal X_n$ by \eqref{adjacent} and the choice of $k$. Proposition~\ref{sqrt} then gives a unitary $u'\in N$, commuting with $A$, for which $\theta_{n+1}=(\Ad u')\psi$ satisfies \eqref{test}. Thus $\theta_{n+1}=(\Ad w_{n+1})\rho$ with $w_{n+1}=u'uw_n$, and this map still permutes the new tower exactly as prescribed. Write $B^{(n)}$ for $B$ of \eqref{pi} at this step. Both $u$ and $u'$ are supported on the old $e_0$, of trace $1/m$, so $\|w_{n+1}-w_n\|_2=\|u'u-1\|_2\le2/\sqrt m$.

The unitaries $w_n$ and their adjoints converge in $L^2$ by \eqref{height}, giving a unitary $w\in N$ and $\theta=(\Ad w)\rho$. The tail of the series gives $\|w-w_{n+1}\|_2\le4/\sqrt h$. For $\|z\|\le2$ and $r\le Lm$, telescoping \eqref{product} gives
\[
   \|\theta^r(z)-\theta_{n+1}^r(z)\|_2\le 4r\|w-w_{n+1}\|_2\le16Lm/\sqrt h.
\]
By \eqref{stable} and \eqref{test},
\begin{equation}\label{limitest}
 \Delta_{L_n,m_n}(\theta,x-E_{B^{(n)}}x)<11/\sqrt{L_n}
                    \quad (x\in\mathcal X_n).
\end{equation}
The level zero of every subsequent tower lies under the old $e_0$ by \eqref{compat}. Thus the cumulative change from the intermediate $\psi$ of this step to $\theta$ is conjugation by a single unitary in $N$ supported on $e_0$, since this is true for each finite product of the changes and is preserved by limits in the $2$-norm. Lemma~\ref{prefix} therefore gives the exact identity
\begin{equation}\label{limitB}
 B^{(n)}=\spn\{e_i a x e_l:i,l<m_n,\ a\in A_{n+1},\
                          x\in\I_{i+1,l+1}(\theta)\}.
\end{equation}
Here $e_i$ are the levels of height $m_n$.

\partproof{The invariant abelian algebra}
Put $A_\infty=\bigvee_n A_n\subset N$. The maps $\theta_n$ converge pointwise in $L^2$ to $\theta$, and their inverses on $N$ converge to $\theta^{-1}:N\to M$ since $\theta_n^{-1}(y)=\rho^{-1}(w_n^*yw_n)$. Every $A_r$ lies in $A_n$ for $n\ge r$, and $\theta_n$ permutes $A_n$. It follows that $\theta(A_\infty)=A_\infty$, in particular $A_\infty\subset\bigcap_j\theta^j(M)$.

Write $e_i^{(r)}$, $X_a^{(r)}$ for the levels and letters at stage $r$. Each level partition is cycled by $\theta$. The letter partition at any fixed stage has independent two-sided translates with law $q_r$, independent also of all the levels. Indeed take a finite set of translated letters and levels and consider first the translates by $\theta_n$ in place of $\theta$, with $n$ large. The projection $\theta_n^j(X_a^{(n)})$ is the sum of the $p_{W,c}^{(n)}$ with $W_{c-j}=a$, indices modulo $m_n$. The level $c$ is uniform and independent of the word $W$. Conditional on the level, distinct times $j$ in an interval of length at most $m_n$ read distinct coordinates of $W$, hence have the product law. Earlier letters are obtained by coarsening, and earlier levels by reduction modulo the old heights. For a fixed $x\in A_r$ and a fixed integer $j$, $\theta_n^j(x)\to\theta^j(x)$ in $L^2$. For $j<0$ this follows by induction, since $\theta_n^{j}(x)\in A_n\subset N$, $\theta^{j}(x)\in A_\infty\subset N$, and the maps $\theta_n^{-1}$ are isometric for the $2$-norm on $N$ and converge there pointwise to $\theta^{-1}$. Thus the finite joint laws pass to the limit.

Conversely, every old word projection is determined by its level and the translated letters. For $m=m_r$ we have
\begin{equation}\label{read}
          p_{w,i}^{(r)}
               =e_i^{(r)}\prod_{j=0}^{m-1}\theta^{\,i-j}(X_{w_j}^{(r)}).
\end{equation}
Indeed in any later tower, at a level congruent to $i$ modulo $m$, the indicated letters read precisely the length-$m$ block containing that level, by \eqref{compat}. This identity holds with $\theta_n$ on $A_n$ and passes to the limit. Thus the dynamics on $A_\infty$ is the independent product of the inverse limit of the cycles and a bilateral Bernoulli shift. For $t=\infty$ the base is the product of countably many fair bits. The inverse limit of the cycles is ergodic, since the time averages of functions of any one level partition converge to their means. Its product with the Bernoulli shift is ergodic by mixing of the latter.

\partproof{Ergodicity}
Equations \eqref{unsigned} and \eqref{limitest} give
\begin{equation}\label{delta}
                   \delta_\theta(x-E_{B^{(n)}}x)\longrightarrow0
                   \qquad(x=x^*\in M).
\end{equation}
Indeed this holds for $x$ in the dense list. It extends to all $x$, since $\delta_\theta$ is $1$-Lipschitz for the $2$-norm by \eqref{stable} and the maps $1-E_{B^{(n)}}$ do not increase this norm.

Assume now that $\rho$ is proper or aperiodic, and write $T=\bigcap_{j\ge1}\theta^j(M)$. We claim that $E_T(B^{(n)})\subset A_{n+1}$. For $1\le a<b$, the expectation of $\I_{a,b}(\theta)$ onto $\theta^a(M)$ is zero. Otherwise pulling back by $\theta^a$ gives a nonzero $v\in M$ with $yv=v\theta^{b-a}(y)$ for every $y\in M$. Then $vv^*$ is central, hence scalar, and finiteness makes $v$ a scalar multiple of a unitary. This forces $\theta^{b-a}$ to be an inner automorphism, which is impossible if $\rho$ is proper, and contradicts aperiodicity by \eqref{product} otherwise. Since $T\subset\theta^a(M)$ and $\I_{b,a}(\theta)=\I_{a,b}(\theta)^*$, it follows that $E_T$ vanishes on $\I_{a,b}(\theta)$ whenever $a\ne b$. For $a=b$ the expectation of $D_a(\theta)$ onto the factor $\theta^a(M)$ is scalar. Since $A_{n+1}\subset T$, the claim follows by \eqref{limitB} and bimodularity.

Let $p$ be a fixed projection of $\theta$. It belongs to $T$, and $E_{A_\infty}p=\tau(p)1$ by ergodicity on $A_\infty$. Indeed $E_{A_\infty}p$ is fixed since $\theta(A_\infty)=A_\infty$ and $\theta$ preserves the trace. For $b\in B^{(n)}$ we have $E_T(b)\in A_\infty$, so that $\tau(pb)=\tau(pE_T(b))=\tau(p)\tau(b)$. Thus $E_{B^{(n)}}p=\tau(p)1$ for all $n$. Apply \eqref{delta} to $p$ and use the partition $(p,1-p)$ at every time to obtain
\[
             2\tau(p)(1-\tau(p))\le\delta_\theta(p-\tau(p)1)=0 .
\]
Thus $\theta$ is ergodic.

\begin{remark}\label{abeltest}
Let $\rho$ be proper or aperiodic, as above. If in addition $D_j(\rho)=\C$ for every $j\ge1$, then $\I_{a,b}(\theta)=0$ for $a\ne b$. In fact a nonzero intertwiner would be proportional to a unitary, by considering the products with its adjoint. This contradicts multiplicativity of the index in the proper case and outerness of the nonzero powers in the other case. Thus $B^{(n)}=A_{n+1}$ and \eqref{delta} gives
\begin{equation}\label{invisible}
                    \delta_\theta(x-E_{A_\infty}x)=0\qquad(x=x^*\in M).
\end{equation}
Suppose that $x$ is a self-adjoint contraction whose images $\theta^{jq}(x)$, $j\ge0$, commute with one another for some integer $q\ge1$. Then $x\in A_\infty$. Indeed, set $z=x-E_{A_\infty}x$. For each $l\ge1$ take a common spectral partition $(p_i)$ of the commuting elements $\theta^s(x)$, $s=jq<l$, such that each of them is approximated in norm within $\epsilon$ by a linear combination of the $p_i$ with coefficients of absolute value at most one. For each such $s$,
\[
 \sum_i|\tau(p_i\theta^s(z))|\ge|\tau(\theta^s(x)\theta^s(z))|-\epsilon\|z\|_1
                              =\|z\|_2^2-\epsilon\|z\|_1 .
\]
Since there are at least $l/q$ such $s$, we get $\Delta_{l,1}(\theta,z)\ge(\|z\|_2^2-\epsilon\|z\|_1)/q$. Letting $\epsilon\to0$ and $l\to\infty$ we obtain $\delta_\theta(z)\ge\|z\|_2^2/q$, so that $z=0$ by \eqref{invisible}. The argument applies to any subalgebra in place of $A_\infty$ for which \eqref{invisible} holds.
\end{remark}

\section{An upper bound for the entropy}\label{cut}

We return to an arbitrary $\rho$ of finite index, with $\theta$ constructed in $\S$\ref{limit}. The bilateral Bernoulli shift of that section acts on a subalgebra of the tail $\bigcap_j\theta^j(M)$, and $d(\theta)=d(\rho)$ by \eqref{product}. Hence $\cnt(\theta)\ge\cs(\theta)\ge d(\rho)+t$ by \eqref{lower}. This settles $t=\infty$. Assume $t<\infty$.

\begin{lemma}\label{clock}
For each fixed $n$,
\begin{equation}\label{boundB}
                  H(\theta,B^{(n)})\le d(\rho)+t .
\end{equation}
\end{lemma}
\begin{proof}
Put $m=m_n$, $h=m_{n+1}$, $A=A_{n+1}$ and $D_j=D_j(\theta)$. If all off-diagonal intertwiners vanish, \eqref{limitB} puts $B^{(n)}$ in $A\vee D_m$. Its first $p$ translates then lie in $D_{p+m}\vee\bigvee_{s<p}\theta^s(A)$, and \eqref{boundB} follows by counting letters. In general we arrange the intertwiners in a matrix of corners over a longer cycle. The point is that we can still compute the entropy of the resulting finite dimensional algebra on its diagonal corners.

Let $\ell$ be one of the heights $m_{n+2},m_{n+3},\ldots$, with levels $f_0,\ldots,f_{\ell-1}$, and let $p\ge1$ be an integer. In particular $\ell>2m$. We shall show that the algebras $B^{(n)},\theta(B^{(n)}),\ldots,\theta^{p-1}(B^{(n)})$ are all contained, up to a small error in the $2$-norm, in one finite dimensional algebra $J$, and that $\limsup_pp^{-1}H(J)\le d(\rho)+t$. Put
\[
       r_a=p+a\quad(0\le a<\ell),\qquad
       P=\bigvee_{k=1}^{p+\ell-1}\theta^{-k}(A)\subset A_\infty .
\]
Here $\theta$ acts on $A_\infty$ as an automorphism, and $P$ is finite dimensional and abelian. With $\I_{r,s}=\I_{r,s}(\theta)$ let
\[
       J=\sum_{a,b=0}^{\ell-1}
            f_a\,\theta^{r_a}(P)\,\I_{r_a,r_b}\, f_b ,
\]
where products of spaces denote linear spans. This is a finite dimensional unital $*$-algebra. Indeed, for $x\in\I_{r_a,r_b}$ we have
\[
       xf_b=f_ax,\qquad x\theta^{r_b}(y)=\theta^{r_a}(y)x\quad(y\in P),
\]
the first equality by taking $y=f_c$, $c\equiv-p\pmod\ell$, in the definition of $\I_{r_a,r_b}$, since $\theta^{r_a}(f_c)=f_a$ and $\theta^{r_b}(f_c)=f_b$. Thus coefficients pass through the intertwiners, and $\I_{r_a,r_b}\I_{r_b,r_c}\subset\I_{r_a,r_c}$, $\I_{r_a,r_b}^*=\I_{r_b,r_a}$. Each $f_a$ belongs to $J$ and the intertwiner spaces are finite dimensional.

A partition into minimal projections in the diagonal corners is also minimal in $J$, since $eJe=e(f_aJf_a)e$ for $e\le f_a$. Hence
\[
 H(J)=H\Big(\bigoplus_a f_aJf_a\Big),\qquad
 \bigoplus_a f_aJf_a\ \subset\
 D_{p+\ell-1}\vee W^*(f_0,\ldots,f_{\ell-1})
      \vee\bigvee_{u=1-\ell}^{p+\ell-2}\theta^u(A).
\]
Indeed $\I_{r_a,r_a}=D_{r_a}$ and $1-\ell\le r_a-k\le p+\ell-2$.
The $\ell$ levels refine the $h$ levels by \eqref{compat}. Hence by \eqref{read} the last join is contained in the algebra generated by the $f_a$ and the translates by $\theta^v$, $-\ell-h\le v\le p+\ell+h$, of the letter partition of $A$, which has entropy $t$. Since $D_{p+\ell-1}$ commutes with the tail and has product trace with it,
\begin{equation}\label{hj}
       H(J)\le H(D_{p+\ell-1})+\ln\ell+(p+2\ell+2h+1)t .
\end{equation}

To avoid wrapping around the cycle put $F=\sum_{a=m-1}^{\ell-1}f_a$. We claim
\begin{equation}\label{compress}
      F\theta^s(B^{(n)})F\subset J\qquad(0\le s<p).
\end{equation}
For $x\in\I_{i+1,j+1}$ in \eqref{limitB}, the intertwining relation applied to the levels gives as above
$\theta^s(x)f_b=f_{b+i-j}\theta^s(x)$, with indices modulo $\ell$.
Thus $f_a\theta^s(x)f_b\ne0$ requires $a-b\equiv i-j\pmod\ell$. Inside $F$ we have $|a-b|\le\ell-m$ and $|i-j|\le m-1$, so equality holds over the integers. It follows that
\[
       r_a-(s+i+1)=r_b-(s+j+1)\ge0 .
\]
Apply the intertwining identity for $x$ to $\theta^{r_a-s-i-1}(y)$, $y\in M$, and then apply $\theta^s$. This gives $\theta^s(x)\in\I_{r_a,r_b}$. The other factors in \eqref{limitB} translate into $\theta^s(A)\subset\theta^{r_c}(P)$ for every $c$, since $1\le r_c-s\le p+\ell-1$. This proves \eqref{compress}.

For $z\in B^{(n)}$ comparison with $F\theta^s(z)F$ gives
\[
        \|\theta^s(z)-E_J\theta^s(z)\|_2
               \le 2\|z\|\sqrt{(m-1)/\ell}\qquad(0\le s<p).
\]
Apply Lemma~\ref{compare} to the restrictions $\gamma_s$ of $\theta^s$ to $B^{(n)}$ and to $E_J\gamma_s$, $0\le s<p$. Since $\sum_i|\tau(a_iy)|\le\|y\|_1\le\|y\|_2$ for $y=y^*$ and any partition $(a_i)$ of the unity, its hypothesis holds with an $\epsilon_\ell$ which does not depend on $p$ and tends to zero as $\ell\to\infty$. The maps $E_J\gamma_s$ take values in $J$, so that their joint entropy is at most $H(J)$. Hence the joint entropy of $B^{(n)},\ldots,\theta^{p-1}(B^{(n)})$ is at most $H(J)+p\,c(\epsilon_\ell)$, with $c(\epsilon)\to0$ as $\epsilon\to0$. Divide by $p$, use \eqref{hj} and let first $p\to\infty$, with $\ell$ fixed. As $d(\theta)=d(\rho)$, this gives $H(\theta,B^{(n)})\le d(\rho)+t+c(\epsilon_\ell)$. Letting $\ell\to\infty$ we obtain \eqref{boundB}.
\end{proof}

\begin{proof}[Conclusion of the proof of Theorem~\ref{main}]
By \eqref{delta} the algebras $B^{(n)}$ satisfy the hypothesis of \eqref{ratecriterion}. Hence
\[
       \cnt(\theta)=\cs(\theta)=\lim_n H(\theta,B^{(n)})\le d(\rho)+t
\]
by Lemma~\ref{clock}. Together with the lower bound and the ergodicity assertion of $\S$\ref{limit}, this proves the assertions on $\theta$. The first assertion of the theorem follows, since $H((\Ad u)\rho)\ge d(\rho)$ for every $u\in\U(N)$ by the remarks after \eqref{product}.
\end{proof}

\section{Inner perturbations of entropy zero}\label{pure}

The algebra $A_\infty$ of $\S$\ref{limit} is diffuse and is contained in every $\theta^j(M)$, even when $t=0$. We show in this section, for an arbitrary $M$, that if all the algebras $D_j(\rho)$ are scalar, and $\rho$ is proper or aperiodic, then there are also inner perturbations of $\rho$ of entropy zero which leave invariant no nonscalar abelian subalgebra.

\begin{theorem}\label{baire}
Let $\rho:M\to N\subset M$ be as in Theorem~\ref{main}, with $\rho^j(M)'\cap M=\C$ for $j\ge1$. In case $N=M$ suppose that $\rho$ is aperiodic, i.e., all its positive powers are outer. There is a subset of $\U(N)$, which is a dense $G_\delta$ both for the uniform topology and for the $2$-norm topology, such that for every $w$ in it and $\theta=(\Ad w)\rho$ we have
\[
         H(\theta)=\cnt(\theta)=0 ,
\]
and if $B\subset M$ is an abelian subalgebra with $\theta^q(B)\subset B$ for some $q\ge1$, then $B=\C$.
\end{theorem}

\begin{proof}
\textit{A simultaneous application of \eqref{reduced}.} ---\enspace Fix $\psi=(\Ad w)\rho$, $w\in\U(N)$, and $l\ge1$, and put
\[
 Q=\{\operatorname{diag}(y,\psi(y),\ldots,\psi^l(y))\mid y\in M\}
       \subset M_{l+1}(M).
\]
Then $Q'\cap M_{l+1}(M)$ consists of the diagonal scalar matrices. Indeed an off-diagonal entry $x$ of an element of the commutant satisfies $\psi^i(y)x=x\psi^j(y)$, $y\in M$, with $i\ne j$, and vanishes by the argument of Remark~\ref{abeltest}, while the diagonal entries belong to $\psi^i(M)'\cap M=\C$, $0\le i\le l$.

Apply \eqref{reduced} and write $V=\operatorname{diag}(\psi^i(v))_{0\le i\le l}$, $v\in\U(M^\omega)$, $v_i=\psi^i(v)$. Then each $v_i$ is a Haar unitary and
\[
 \tau(b_0 v_{i_1}^{k_1} b_1\cdots v_{i_a}^{k_a}b_a)=0
\]
if $a\ge1$, $k_j\ne0$, $b_j\in M$, and $\tau(b_j)=0$ whenever $i_j=i_{j+1}$. Indeed put $b_j$ in position $(i_j,i_{j+1})$ for $1\le j<a$, and $b_0,b_a$ in positions $(0,i_1),(i_a,0)$. For $1\le j<a$ the matrix so obtained is orthogonal to $Q'\cap M_{l+1}(M)$, being off-diagonal if $i_j\ne i_{j+1}$ and of trace zero otherwise. Thus \eqref{reduced} applies, and the word, which appears in position $(0,0)$, has trace zero. In other words $v_0,\ldots,v_l$ are freely independent Haar unitaries, free from $M$.

\partproof{Entropy zero}
It suffices to prove $\delta_\theta(z)=0$ for each centered self-adjoint $z$. Then \eqref{ratecriterion} with $Q_j=\C$ gives $\cnt(\theta)=0$, and the argument of Remark~\ref{abeltest}, with $\C$ in place of $A_\infty$, gives the assertion on abelian subalgebras.

Fix $L\ge2$ and a finite list of centered self-adjoint contractions $z$. The condition $\Delta_{L,b}(\theta,z)<4/\sqrt L$ for all these $z$ and some common $b\ge1$ is open in either topology by \eqref{stable}. To prove norm density, start at any $\psi=(\Ad w)\rho$ and perturb by $\phi=\Ad(\psi(u))\psi$ with $u$ uniformly close to $1$. Take $f(\xi)=\exp(i\epsilon\Re\xi)$ on $\T$ with $\epsilon>0$ small enough, let $r=|\int_{\T} f|<1$ for normalized Haar measure, and choose $b$ such that $r^b\le1/2$. Set $T_0=(L-1)b$.

Apply the above with $l=T_0$, take $u=f(v)$ in the ultrapower, and put $W_0=1$ and $W_s=f(v_1)\cdots f(v_s)$. In $L^2(W^*(M,v_1,\ldots,v_{T_0}))$ let $P$ project onto the closed span of free reduced words starting with a centered letter from $M$, including single such letters. Then $\psi^s(z)$ sends $P^\perp$ into the range of $P$. For $s<t$ we have $W_s^*W_t=f(v_{s+1})\cdots f(v_t)$. Put $c=\int_{\T}f$ and $f^\circ=f-c$, and expand this product by writing $f(v_i)=c+f^\circ(v_i)$. A nonempty product of the letters $f^\circ(v_i)$ with increasing indices sends the range of $P$ into its complement, by prepending. Thus
\[
                 PW_s^*W_tP=c^{\,t-s}P,\qquad \|PW_s^*W_tP\|= r^{t-s}.
\]
Put $P_s=W_sPW_s^*$. The addition map from the direct sum of the ranges of $P_{jb}$, $0\le j<L$, has Gram matrix with block norms $r^{b|i-j|}\le2^{-|i-j|}$. Its row and column sums of norms are at most three, so $\|\sum_{j<L}P_{jb}\|\le3$.

For unitary lifts $v^{(a)}$ of $v$ take $\phi_a=(\Ad\psi(f(v^{(a)})))\psi$. By \eqref{product}, $Z_j=(\phi_a^{jb}(z))_\omega=W_{jb}\psi^{jb}(z)W_{jb}^*$ has zero compression to $1-P_{jb}$. Thus Lemma~\ref{transfer} gives an ultralimit at most $2\sqrt{3/L}<4/\sqrt L$. Since the list is finite, the same index $a$ can be chosen for all its elements, which proves density in both topologies. Intersect over $L$ and over the finite parts of a countable $L^2$-dense list of centered self-adjoint contractions. Since $\U(N)$ is complete in both metrics, the intersection is a dense $G_\delta$ in either topology. For $\theta$ in it \eqref{unsigned} gives $\delta_\theta(z)\le4/\sqrt L$ for all $L$ and all $z$ in the list, so $\delta_\theta(z)=0$. By \eqref{stable} this holds for all centered self-adjoint $z$.
\end{proof}

\section{Invariant maximal abelian subalgebras. Applications to the free group factors}\label{mix}

Suppose that $M$ and $\rho$ satisfy the assumptions of Theorem~\ref{baire}. By Remark~\ref{noband}, in the construction of Theorem~\ref{main} we are then free to choose the subdivisions of each of the projections $p_{w,0}$. We show that this enables us to prescribe a further property of the abelian algebra $A_\infty$.

\begin{theorem}\label{masa}
Let $\rho:M\to N\subset M$ be as in Theorem~\ref{baire}. For each $0\le t\le+\infty$ there exists $w\in\U(N)$ such that $\theta=(\Ad w)\rho$ is ergodic, $H(\theta)=\cnt(\theta)=t$, and there is a maximal abelian subalgebra $A\subset M$ with $\theta(A)=A$ such that if $B\subset M$ is abelian and $\theta^q(B)\subset B$ for some $q\ge1$, then $B\subset A$. In particular $A$ is the only maximal abelian subalgebra of $M$ left invariant by a positive power of $\theta$.
The restriction to $A$ is the product of a bilateral Bernoulli shift of entropy $t$ and the inverse limit of the cyclic permutations of orders $m_n$ of $\S$\ref{limit}.
\end{theorem}

\begin{proof}
Use the construction of $\S$\ref{limit}, taking also finite increasing sets $\mathcal Y_n$ with union $2$-norm dense in the unit ball of $M$. Denote by $\mathcal P_n$ the minimal projections of $A_n$ and put $\mu_x(p,q)=\|pxq\|_2^2$. We arrange that, for $x\in\mathcal Y_n$, $x^\circ=x-E_{A_n}x$,
\begin{equation}\label{child}
 \sum_{a,b\in\mathcal P_{n+1}}
 \left|\mu_{x^\circ}(a,b)-
     \frac{\tau(a)}{\tau(p)}\frac{\tau(b)}{\tau(q)}\mu_{x^\circ}(p,q)
 \right|\le 2^{-n},
\end{equation}
where $p,q$ are the atoms of $\mathcal P_n$ containing $a,b$, respectively.

Use \eqref{pi} for $s=0$ with $A_n,\theta_n$ in place of $A,\psi$. The proof of \eqref{B} uses only that $\psi$ permutes the atoms of $A$ and cycles the levels, so it applies here. Since the intertwiners between different powers vanish and all $D_j$ are scalar, by the argument of Remark~\ref{abeltest}, the image $Q_0=\pi_0(P)$ has commutant $A_n$. Apply \eqref{reduced} to $Q_0\subset M$, obtaining $V=\pi_0(v)\in Q_0^\omega$. Divide each $p_{w,0}$ by spectral intervals of $V$ of the prescribed relative lengths in Lemma~\ref{refine}. On the other levels of the same word use the same intervals. The latter projections are the images of the first ones under $\theta_n^i$, by the definition of $\pi_0$. For $a=p1_S(V)$, $b=q1_U(V)$, \eqref{child} holds in the ultrapower with left side zero. Indeed put $y=px^\circ q$, which is orthogonal to $A_n$, and expand the indicators in
\[
     \|ax^\circ b\|_2^2=\tau\big(1_U(V)\,y^*\,1_S(V)\,y\big)
\]
into their means and centered functions. The terms containing a centered function vanish by \eqref{reduced}, and there remains the product of the means with $\|y\|_2^2=\mu_{x^\circ}(p,q)$. These means are $\tau(a)/\tau(p)$ and $\tau(b)/\tau(q)$, since $E_{A_n}(1_S(V))$ is the mean of $1_S$, again by \eqref{reduced}.

Use unitary lifts of $v$ in $P$ to lift the subdivisions on the first level to partitions in the corresponding corners of $N$, by applying $\theta_n$. Spectral intervals have null boundary for Haar measure, so their traces converge along $\omega$. In each such corner correct them exactly by transferring pieces of excess trace to the deficient projections. This changes them by $o_\omega(1)$ in $2$-norm. Use the images under $\theta_n^i$ for the other levels and fix an index of the ultrapower for which the finitely many inequalities hold. By Remark~\ref{noband} no permutation of these subdivisions is necessary, and the subsequent estimates are unchanged. Condition \eqref{child} depends only on the partitions $\mathcal P_n,\mathcal P_{n+1}$. It is not affected by the perturbation in Proposition~\ref{sqrt} nor by the later steps, since these leave $A_{n+1}$ fixed.

Put $A=A_\infty$. For fixed $x$ in the union of the lists and all large $n$ we have
\[
 d_{n+1}(x):=\sum_{a\in\mathcal P_{n+1}}\|axa\|_2^2
 \le\|E_{A_n}x\|_2^2+k^{-1}\|x^\circ\|_2^2+2^{-n}.
\]
Here $k=m_{n+1}/m_n$, which tends to infinity with $n$. The inequality holds since each relative weight is at most $1/k$ and the mixed terms with $E_{A_n}x$ sum to zero. As $d_n(x)$ decreases and majorizes $\|E_Ax\|_2^2$, we get $d_n(x)\to\|E_Ax\|_2^2$. This extends by continuity to all $x$, since $d_n(x)^{1/2}$ is the $2$-norm of an orthogonal projection of $x$. For $x\in A'\cap M$ we have $d_n(x)=\|x\|_2^2$, so that $A$ is maximal abelian. The assertion on the abelian subalgebras $B$ follows from Remark~\ref{abeltest}. The other assertions follow from $\S\S$\ref{limit}--\ref{cut}.
\end{proof}

\begin{corollary}\label{fg}
Let $\rho$ be the free shift of $L(\F_\infty)$, or let $\rho$ be induced on $L(\F_r)$, $2\le r<\infty$, by the automorphism $a\mapsto ab$ fixing all generators other than $a$, where $b$ is another free generator. In the outer class of $\rho$ there exist, for every $0\le t\le+\infty$, ergodic automorphisms of entropy $t$ with a unique invariant maximal abelian subalgebra. In the same outer class there exist automorphisms of entropy zero no positive power of which leaves invariant any nonscalar abelian subalgebra.
\end{corollary}
\begin{proof}
Denote by $a_j$, $j\in\Z$, the free generators in the first case, with $\rho(a_j)=a_{j+1}$. A unitary implementing $\rho^k$ would have square summable Fourier coefficients constant on the orbits of $g\mapsto a_k g a_0^{-1}$. For $k\ne0$ all orbits are infinite, as is seen in the abelianization. In the second case $\rho^k(a)=ab^k$, and one uses $g\mapsto ab^k g a^{-1}$ in the same way. Thus both automorphisms are aperiodic and the result follows by Theorems~\ref{baire} and \ref{masa}.
\end{proof}

The free shift $\rho$ itself has zero entropy \cite{S1,S3}, cf.\ \cite[(3.5) and Thm.~8.3]{St}, and it leaves invariant no injective subalgebra other than the scalars \cite{S1}, cf.\ \cite[Section~8]{St}, in particular no nonscalar abelian subalgebra. For the second class of automorphisms in the corollary the latter property does not hold for $\rho$ itself, since $\rho$ fixes $b$. The two assertions of Corollary~\ref{fg} at $t=0$ give nonconjugate representatives of the outer class of $\rho$, distinguished by their invariant abelian subalgebras.

\begin{example}
There are also proper endomorphisms of $L(\F_\infty)$ to which Theorems~\ref{baire} and \ref{masa} apply. Let $G$ be the kernel of the homomorphism of $\F_\infty$ onto $\Z/d\Z$ sending one generator to $1$ and all the others to $0$, $d\ge2$. By the Schreier theorem $G\simeq\F_\infty$. An isomorphism onto $G$ induces an endomorphism of index $d$. All iterated ranges are group algebras of finite index subgroups. Since centralizers of nonidentity elements in $\F_\infty$ are cyclic, every such element has infinite conjugacy orbit under each of these subgroups, hence all $D_j$ are scalar, as required in these theorems.
\end{example}

\medskip
\noindent\small\textsc{Remus Nicoara}, Department of Mathematics, University of Tennessee, Knoxville, TN, USA.

\smallskip
\noindent\textsc{Sorin Popa}, Department of Mathematics, University of California, Los Angeles, CA, USA.
\end{document}